\documentclass[11pt,a4paper]{article}
\usepackage[T1]{fontenc}
\usepackage[margin=25mm,top=23mm,bottom=24mm,footskip=12mm]{geometry}
\usepackage{amsmath,amssymb,amsthm,mathtools}
\usepackage{newtxtext,newtxmath}
\let\le\leqslant
\let\ge\geqslant
\usepackage{microtype}
\usepackage{enumitem,needspace,etoolbox}
\usepackage[hidelinks,unicode,bookmarksnumbered,breaklinks,hyperfootnotes=false]{hyperref}
\hypersetup{
  pdftitle={Weighted estimates for maximal truncations of singular integrals with variable kernels},
  pdfauthor={Dang Zheng, Dashan Fan, Jinyu Jiang},
  pdfkeywords={Variable kernels, maximal truncations, L log L, Dini condition, weak type (1,1), Muckenhoupt weights},
  pdflang={en},
  pdfsubject={Weighted strong and weak type estimates for singular integrals with variable kernels}
}
\title{Weighted estimates for maximal truncations\\[3pt]of singular integrals with variable kernels}
\author{Dang Zheng \and Dashan Fan \and Jinyu Jiang}
\date{}
\numberwithin{equation}{section}
\allowdisplaybreaks[1]
\setlist[enumerate]{leftmargin=2.6em,label=\textup{(\roman*)},itemsep=2pt,parsep=0pt,topsep=3pt}
\setlist[itemize]{leftmargin=2.25em,itemsep=2pt,parsep=0pt,topsep=3pt}
\theoremstyle{plain}
\newtheorem{theorem}{Theorem}[section]
\newtheorem{lemma}[theorem]{Lemma}
\newtheorem{proposition}[theorem]{Proposition}

\theoremstyle{remark}
\newtheorem*{remark}{Remark}

\newcommand{\R}{\mathbb{R}}
\newcommand{\C}{\mathbb{C}}
\newcommand{\Z}{\mathbb{Z}}
\newcommand{\N}{\mathbb{N}}
\newcommand{\Sn}{S^{n-1}}
\newcommand{\Om}{\Omega}
\newcommand{\dd}{\,\mathrm{d}}
\newcommand{\LL}{L\log L}
\newcommand{\La}[1]{L(\log L)^{#1}}
\newcommand{\TOm}{T_{\Om}}
\newcommand{\Ts}{T_{\Om}^{*}}
\newcommand{\HH}{H^1}
\DeclareMathOperator*{\essinf}{ess\,inf}
\DeclareMathOperator*{\esssup}{ess\,sup}
\DeclareMathOperator{\supp}{supp}
\DeclareMathOperator{\sgn}{sgn}
\DeclareMathOperator{\dist}{dist}

\AtBeginEnvironment{theorem}{\Needspace{5\baselineskip}}
\AtBeginEnvironment{lemma}{\Needspace{4\baselineskip}}
\AtBeginEnvironment{proposition}{\Needspace{4\baselineskip}}
\AtBeginEnvironment{remark}{\Needspace{4\baselineskip}}

\begin{document}

\renewenvironment{abstract}
  {\small{\centering\bfseries\abstractname\par}\smallskip\noindent}
  {\par}

\makeatletter
{\centering\LARGE\bfseries\boldmath\@title\par}
\makeatother
\vspace{8pt}
\begingroup
\centering\large
Dang Zheng\textsuperscript{1}\hspace{1.6em}Dashan Fan\textsuperscript{1,2}\hspace{1.6em}Jinyu Jiang\textsuperscript{1,*}\par
\endgroup
\begingroup
\renewcommand{\thefootnote}{}
\footnotetext{%
  \begin{tabular}[t]{@{}r@{\hspace{.35em}}l@{}}
    \textsuperscript{1} & School of Mathematical Sciences, Zhejiang Normal University, Jinhua 321004, China.\\
    \textsuperscript{2} & Department of Mathematical Sciences, University of Wisconsin--Milwaukee, Milwaukee, WI 53211, USA.\\
    \textsuperscript{*} & \textit{Corresponding author.} Jinyu Jiang, \href{mailto:jyjiang@zjnu.edu.cn}{\texttt{jyjiang@zjnu.edu.cn}}.\\
    & D.~Zheng\quad \href{mailto:202520500542@zjnu.edu.cn}{\texttt{202520500542@zjnu.edu.cn}}\qquad D.~Fan\quad \href{mailto:fan@uwm.edu}{\texttt{fan@uwm.edu}}
  \end{tabular}}
\endgroup
\vspace{8pt}

\begin{abstract}
Let $n\ge2$ and let $\Om$ be a measurable kernel on $\R^n\times\Sn$ with spherical mean zero. We prove that the maximal truncation $\Ts$ is bounded on $L^p(\R^n)$ for every $1<p<\infty$ if the odd and even parts satisfy
\[
 \esssup_x|\Om_{\mathrm{o}}(x,\cdot)|\in L^1(\Sn),\qquad
 \esssup_x|\Om_{\mathrm{e}}(x,\cdot)|\in\LL(\Sn).
\]
The exponent $1$ is sharp for the even part. The strong $L^p(w)$ estimate holds uniformly over this class of kernels if and only if $w$ satisfies the one-dimensional $A_p$ condition uniformly along almost every line. If $\esssup_x\|\Om(x,\cdot)\|_{L^{q,\infty}(\Sn)}<\infty$, $1<q<\infty$, then for $q'=q/(q-1)\le p<\infty$ the largest Muckenhoupt class $A_s$ that guarantees this bound is $A_{p/q'}$. We construct a smooth even kernel for which $\|\Om(x,\cdot)\|_{\LL(\Sn)}\to0$ as $|x|\to\infty$, yet the principal value $\TOm$ fails weak type $(p,p)$ for every $1\le p<\infty$.

At the endpoint, the local angular $L^1$-Dini condition gives weighted weak type $(1,1)$ for both operators whenever $w\in A_1(\R^n)$. The rotational $L^\infty$-Dini condition implies this local condition. We construct a smooth variable kernel $\Phi$ such that every nontrivial real combination $\Om(x,\theta)=\alpha\Phi(x,\theta)+\beta\Phi(x,-\theta)$ is bounded and satisfies the rotational $L^r$-Dini condition simultaneously for all $1\le r<\infty$. For each such kernel, both weak type $(1,1)$ estimates fail even for $w=1$, and $\TOm$ fails to map $\HH(\R^n)$ boundedly into $L^{1,\infty}(\R^n)$.
\end{abstract}

\smallskip
{\footnotesize
\par}

\section{Introduction}\label{sec:intro}

Let $n\ge2$. Write $y'=y/|y|$ for $y\ne0$, let $\sigma$ be normalized surface measure on $\Sn$, and put $\omega=|\Sn|=2\pi^{n/2}/\Gamma(n/2)$. Suppose that $\Om:\R^n\times\Sn\to\C$ is jointly measurable and that, for almost every $x\in\R^n$,
\[
 \Om(x,\cdot)\in L^1(\Sn),\qquad
 \int_{\Sn}\Om(x,\theta)\dd\sigma(\theta)=0.
\]
For $f\in C_c^\infty(\R^n)$ and $\varepsilon>0$ define
\begin{equation}\label{eq:defT}
 \TOm^\varepsilon f(x)=\int_{|y|>\varepsilon}
 \frac{\Om(x,y')}{|y|^n}f(x-y)\dd y,\qquad
 \Ts f(x)=\sup_{\varepsilon>0}|\TOm^\varepsilon f(x)|.
\end{equation}
We denote the principal value by $\TOm f=\lim_{\varepsilon\downarrow0}\TOm^\varepsilon f$ whenever the limit exists. The odd and even parts in the angular variable are
\[
 \Om_{\mathrm{o}}(x,\theta)=\frac{\Om(x,\theta)-\Om(x,-\theta)}2,\qquad
 \Om_{\mathrm{e}}(x,\theta)=\frac{\Om(x,\theta)+\Om(x,-\theta)}2.
\]
For convolution kernels, Calder\'on and Zygmund \cite[Theorem~1]{CZ} proved that $\Ts$ is bounded on $L^p(\R^n)$ for $1<p<\infty$ if $\Om_{\mathrm{o}}\in L^1(\Sn)$ and $\Om_{\mathrm{e}}\in\LL(\Sn)$.

For variable kernels, let $1<q<\infty$ and $q'=q/(q-1)$. Under the assumptions
\[
 \esssup_x|\Om_{\mathrm{o}}(x,\cdot)|\in L^1(\Sn),\qquad
 \esssup_x\|\Om_{\mathrm{e}}(x,\cdot)\|_{L^q(\Sn)}<\infty,
\]
Calder\'on and Zygmund \cite[Theorems~2 and~3]{CZ} obtained $L^p$ boundedness of $\Ts$ for $q'\le p<\infty$, and for all $1<p<\infty$ in the odd case. Under the size assumption $\esssup_x\|\Om(x,\cdot)\|_{L^q(\Sn)}<\infty$, their odd kernel \cite[p.~306]{CZ} gives failure of strong type $(p,p)$ for
\[
 1<p\le \frac{nq}{n(q-1)+1}.
\]
For fixed $n$ and uniformly bounded $L^q$ sections, Calder\'on and Zygmund \cite{CZ78} extended the range for $\TOm$. The estimates of Christ, Duoandikoetxea and Rubio de Francia \cite{CDR} yield the corresponding bounds for $\Ts$ \cite[Corollary~12]{Du91}. For $n=2$ or $q\ge(n+1)/n$, the sharp range for both operators is $nq/[n(q-1)+1]<p<\infty$.

Taking the supremum in $x$ first strengthens the assumption on the even part, since
\[
 \esssup_x\|\Om_{\mathrm{e}}(x,\cdot)\|_{L^q(\Sn)}
 \le \big\|\esssup_x|\Om_{\mathrm{e}}(x,\cdot)|\big\|_{L^q(\Sn)} .
\]
On the sphere, $\LL(\Sn)$ embeds continuously into the real Hardy space $\HH(\Sn)$, and the two norms are equivalent for nonnegative functions. This follows from the maximal characterization of $\HH(\Sn)$ \cite{CW,RW} and Stein's $\LL$ theorem \cite{StLL} in local coordinates. Since $\esssup_x|\Om_{\mathrm{e}}(x,\cdot)|$ is nonnegative, we focus on the $\LL$ condition for this function.

Let $1<p<\infty$. In the first two questions we assume $\esssup_x|\Om_{\mathrm{o}}(x,\cdot)|\in L^1(\Sn)$.
\begin{enumerate}[label=(\arabic*),ref=\arabic*,leftmargin=2.35em]
 \item\label{q:range} If $\esssup_x|\Om_{\mathrm{e}}(x,\cdot)|\in L^q(\Sn)$, does the $L^p$ range of $\Ts$ extend from $q'\le p<\infty$ to all $1<p<\infty$? Does this remain true with $L^{q,\infty}(\Sn)$ in place of $L^q(\Sn)$?
 \item\label{q:upper} Determine whether $\esssup_x|\Om_{\mathrm{e}}(x,\cdot)|\in\LL(\Sn)$ suffices for the same $L^p$ bounds.
 \item\label{q:sections} For even kernels $\Om=\Om_{\mathrm{e}}$, consider first the section bound
 \[
   \esssup_x\|\Om_{\mathrm{e}}(x,\cdot)\|_{\LL(\Sn)}<\infty
 \]
 and then the weaker bound
 \[
   \esssup_x\|\Om_{\mathrm{e}}(x,\cdot)\|_{\HH(\Sn)}<\infty.
 \]
 Does each bound alone imply strong type $(p,p)$ for $\TOm$ and $\Ts$? If strong type fails, does weak type $(p,p)$ still hold?
 \item\label{q:endpoint} Find conditions on $\Om(x,\theta)$ that ensure weak type $(1,1)$ for both $\TOm$ and $\Ts$.
\end{enumerate}

\subsection{Main results}\label{sec:main}

We use the Luxemburg norm for $L(\log L)^\alpha(\Sn)$. For $1<q<\infty$ we write
\[
 \|H\|_{L^{q,\infty}(\Sn)}
 =\sup_{\lambda>0}\lambda\,\sigma\{\theta\in\Sn:|H(\theta)|>\lambda\}^{1/q}.
\]

Let $w>0$ a.e.\ be locally integrable, write $w(E)=\int_E w\dd x$, and put, for $1\le p<\infty$,
\[
 \|f\|_{p,w}=\Big(\int_{\R^n}|f|^p w\dd x\Big)^{1/p},\qquad
 \|f\|_{p,\infty;w}=\sup_{\lambda>0}\lambda\,w(\{|f|>\lambda\})^{1/p}.
\]
We omit $w$ when $w=1$. For cubes $Q$ write $\langle w\rangle_Q=w(Q)/|Q|$. The classes $A_1$ and $A_r$, $1<r<\infty$, are defined by
\[
 [w]_{A_1}=\sup_Q\frac{\langle w\rangle_Q}{\essinf_Q w}<\infty,\qquad
 [w]_{A_r}=\sup_Q\langle w\rangle_Q\langle w^{-1/(r-1)}\rangle_Q^{r-1}<\infty.
\]

For $1<p<\infty$ we write $w\in\overline A_p$ if
\[
 [w]_{\overline A_p}=\esssup_{\theta\in\Sn}\,\esssup_{z\in\theta^\perp}
 [w(z+\cdot\,\theta)]_{A_p(\R)}<\infty.
\]

\Needspace{10\baselineskip}
\begin{theorem}\label{thm:upper}
Let $n\ge2$ and $1<p<\infty$. Suppose that $\Om$ is measurable and has spherical mean zero for almost every $x$.
\begin{enumerate}
 \item If $w\in\overline A_p$ and
 \[
  \esssup_x|\Om_{\mathrm{o}}(x,\cdot)|\in L^1(\Sn),\qquad
  \esssup_x|\Om_{\mathrm{e}}(x,\cdot)|\in\LL(\Sn),
 \]
 then
 \begin{equation}\label{eq:positive}
  \|\Ts f\|_{p,w}\le C\Big(
  \big\|\esssup_x|\Om_{\mathrm{o}}(x,\cdot)|\big\|_1+
  \big\|\esssup_x|\Om_{\mathrm{e}}(x,\cdot)|\big\|_{\LL}
  \Big)\|f\|_{p,w},
 \end{equation}
 where $C$ depends only on $n,p$ and $[w]_{\overline A_p}$.
 \item If $1<q<\infty$, $\esssup_x\|\Om(x,\cdot)\|_{L^{q,\infty}(\Sn)}<\infty$, $q'\le p<\infty$ and $w\in A_{p/q'}$, then
 \begin{equation}\label{eq:wq}
  \|\Ts f\|_{p,w}\le C\left(\esssup_x\|\Om(x,\cdot)\|_{L^{q,\infty}(\Sn)}\right)\|f\|_{p,w},
 \end{equation}
 where $C$ depends only on $n,p,q$ and $[w]_{A_{p/q'}}$. For $p=q'$ the weight class is $A_1$.
\end{enumerate}
In both cases, for each $f\in L^p(w)$, all positive truncations converge absolutely on a common set of full measure. As $\varepsilon\downarrow0$, $\TOm^\varepsilon f$ converges to $\TOm f$ almost everywhere and in $L^p(w)$.
\end{theorem}

\begin{remark}
\begin{enumerate}
 \item The exponent $1$ in \eqref{eq:positive} is sharp. The example of Weiss and Zygmund \cite[Theorem~1, Sections~3 and~6]{WZ} yields a mean-zero even convolution kernel in every $\La{\alpha}(\Sn)$, $0\le\alpha<1$, for which $\Ts f=\infty$ almost everywhere for some $f\in L^1\cap L^\infty$.
 \item Taking $w=1$ in \eqref{eq:positive} answers Questions~(\ref{q:range}) and~(\ref{q:upper}) in the affirmative, since $L^{q,\infty}(\Sn)\hookrightarrow\LL(\Sn)$. For general $w$, \eqref{eq:positive} holds uniformly over the stated class if and only if $w\in\overline A_p$. Necessity already follows by testing odd convolution kernels.
 \item For convolution kernels with $\Om\in L^q(\Sn)$ and $w\in A_{p/q'}$, Watson \cite{Wat} proved the $L^p(w)$ bound for $\TOm$ when $p>q'$, and Duoandikoetxea \cite[Theorems~5(i) and~10(i)]{Du} obtained the corresponding bound for $\Ts$ when $p\ge q'$. In \eqref{eq:wq} the weak $L^q$ quasi-norms of the angular sections need only be uniformly bounded in $x$. For $1<p<q'$ the examples of Muckenhoupt and Wheeden \cite[Theorem~1]{MW} rule out the uniform strong type estimate for certain power weights in $A_1$.
 \item The sections in \eqref{eq:wq} need not have a common integrable majorant. Choose disjoint symmetric sets $E_j=-E_j\subset S^{n-1}$ with $m_j=\sigma(E_j)=c j^{-q'}$ for small $c>0$. On disjoint cubes $Q_j$ set $\Om(x,\theta)=m_j^{-1/q}(\chi_{E_j}(\theta)-m_j)$ for $x\in Q_j$, and set $\Om=0$ elsewhere. This even kernel has spherical mean zero and $\sup_x\|\Om(x,\cdot)\|_q\le2$, yet
 \[
   \int_{\Sn}\esssup_x|\Om(x,\theta)|\dd\sigma(\theta)
   \ge \sum_{j\ge1}(1-m_j)m_j^{1/q'}=\infty .
 \]
 \item The class $A_{p/q'}$ in \eqref{eq:wq} is sharp among the Muckenhoupt classes $A_s$. We prove this in Proposition~\ref{prop:weight-sharp} of Section~\ref{sec:notes} using tests adapted from Muckenhoupt and Wheeden \cite[Section~5]{MW} and Watson and Wheeden \cite[pp.~4149--4152]{WW}.
\end{enumerate}
\end{remark}

\begin{theorem}\label{thm:uniform}
For each $n\ge2$ there is a real even kernel $\Om\in C^\infty(\R^n\times\Sn)$ of spherical mean zero such that
\[
 \lim_{|x|\to\infty}\|\Om(x,\cdot)\|_{\LL(\Sn)}=0,
\]
yet $\TOm$ fails weak type $(p,p)$ for every $1\le p<\infty$ and fails to map $\HH(\R^n)$ boundedly into $L^{1,\infty}(\R^n)$. Both failures hold on real mean-zero functions in $C_c^\infty(\R^n)$.
\end{theorem}

\begin{remark}
For the kernel in Theorem~\ref{thm:uniform}, smoothness and decay give $\sup_x\|\Om(x,\cdot)\|_{\LL(\Sn)}<\infty$. By the embedding $\LL(\Sn)\hookrightarrow\HH(\Sn)$, the $\HH(\Sn)$ norms of the sections also tend to zero as $|x|\to\infty$. Thus this even kernel satisfies both section bounds in Question~(\ref{q:sections}). Since $|\TOm f|\le\Ts f$, both operators fail weak type $(p,p)$ and hence strong type $(p,p)$ for every $1<p<\infty$.
\end{remark}

Fix a jointly Borel representative of $\Om$. For $1\le r\le\infty$ put
\begin{equation}\label{eq:localdini}
 \widetilde\omega_r^\Om(t)=\sup_{x\in\R^n}
 \Big\|\sup_{\substack{\eta\in\Sn\\|\eta-\theta|\le t}}
 |\Om(x,\eta)-\Om(x,\theta)|\Big\|_{L^r_\theta(\Sn)},
 \qquad D=\int_0^1\widetilde\omega_1^\Om(t)\frac{\dd t}{t}.
\end{equation}
We call $D<\infty$ the local $L^1$-Dini condition. Wang \cite[(2.5), Corollary~5.1]{Wang} proved unweighted weak type $(1,1)$ for $\TOm$ under a Dini condition of positive order. His modulus evaluates the kernel at the spatial point $x+\rho\theta$ inside the integral and takes the supremum over $x\in\R^n$ and $\rho\ge0$.

\begin{theorem}\label{thm:dini}
Let $n\ge2$. Suppose that $\Om:\R^n\times\Sn\to\C$ is Borel measurable, has spherical mean zero for almost every $x$ and satisfies the local $L^1$-Dini condition. For every $w\in A_1(\R^n)$ and every $f\in L^1(w)$,
\begin{equation}\label{eq:weak}
 \|\Ts f\|_{1,\infty;w}\le C(n,[w]_{A_1})\,D\,\|f\|_{1,w}.
\end{equation}
For each such $f$, all positive truncations converge absolutely on a common set of full measure. The principal value exists almost everywhere and satisfies the same estimate.
\end{theorem}

\begin{remark}
\begin{enumerate}[label=\textup{(\roman*)},ref=\roman*,leftmargin=2.25em]
 \item Theorem~\ref{thm:dini} with $w=1$ gives a sufficient condition in Question~(\ref{q:endpoint}).
\item For convolution kernels of mean zero in $\LL(\Sn)$, Seeger \cite{Se} and Lai \cite[Theorem~1.1]{Lai} proved weak type $(1,1)$ for $\TOm$ and $\Ts$, respectively. The even kernel cited after Theorem~\ref{thm:upper} shows that the exponent $1$ is sharp for the weak type $(1,1)$ estimate for $\Ts$.
 \item Lai and Mi~\cite[Theorem~1.1(i)]{LM} gave both odd and even kernels $\Om_0\in\HH(\Sn)$ for which $T_{\Om_0}$ fails weak type $(1,1)$. Zheng and Jiang~\cite[Theorem~1.1]{Zodd} constructed such an odd kernel satisfying
\[
 \Om_0\in\HH(\Sn)\cap\bigcap_{0\le\beta<1/2}L(\log\log L)^\beta(\Sn).
\]
These examples show that $\Om_0\in\HH(\Sn)$ alone does not imply the weak type $(1,1)$ bounds in Question~(\ref{q:endpoint}), even for convolution kernels.
 \item \textit{Open problem (weak type $(1,1)$).} For odd convolution kernels, $\Om\in L^1(\Sn)$ already gives strong type $(p,p)$ for both operators throughout $1<p<\infty$ by Calder\'on and Zygmund \cite[Theorem~1]{CZ}. Determine the exponents $0<\alpha<1$ for which every odd convolution kernel $\Om\in\La{\alpha}(\Sn)$ satisfies
 \[
  \|\TOm f\|_{1,\infty}\le C_\Om\|f\|_1
  \qquad(f\in C_c^\infty(\R^n)).
 \]
\end{enumerate}
\end{remark}

For $1\le r\le\infty$ define the rotational modulus by
\begin{equation}\label{eq:rot-mod}
 \omega_r^\Om(t)=\sup_{x\in\R^n}
 \sup_{\substack{R\in SO(n)\\\|R-I\|\le t}}
 \big\|\Om(x,R\,\cdot)-\Om(x,\cdot)\big\|_{L^r(\Sn)} .
\end{equation}
Here $\|R-I\|=\sup_{\theta\in\Sn}|R\theta-\theta|$. In \eqref{eq:rot-mod} one rotation acts on the whole sphere. In \eqref{eq:localdini} the nearby direction $\eta$ may depend on $\theta$. Write $D_r$ and $\widetilde D_r$ for the classes of kernels satisfying the rotational and local $L^r$-Dini conditions, respectively. The corresponding requirements are
\[
 \int_0^1\omega_r^\Om(t)\frac{\dd t}{t}<\infty
 \qquad\text{and}\qquad
 \int_0^1\widetilde\omega_r^\Om(t)\frac{\dd t}{t}<\infty .
\]
We identify kernels that agree almost everywhere. Membership in either class means that some jointly Borel representative satisfies the corresponding condition.

\Needspace{9\baselineskip}
For $1<p<q<\infty$ the following diagram gives the inclusions. Each upward arrow denotes strict inclusion of the lower class in the upper one.
\[
 \setlength{\arraycolsep}{.8em}
 \begin{array}{ccccccc}
 D_\infty &\subsetneq& D_q &\subsetneq& D_p &\subsetneq& D_1\\[3pt]
 \Vert && \uparrow && \uparrow && \uparrow\\[3pt]
 \widetilde D_\infty &\subsetneq& \widetilde D_q &\subsetneq& \widetilde D_p &\subsetneq& \widetilde D_1
 \end{array}
\]
For every $1\le p<q<\infty$, the classes $\widetilde D_p$ and $D_q$ are incomparable. The classes $\widetilde D_1$ and $\bigcap_{1\le r<\infty}D_r$ are also incomparable. We prove these assertions in Section~\ref{sec:dini-classes}.

For continuous angular sections, the rotation through the smaller angle carrying $\theta$ to $\eta$ satisfies $\|R-I\|=|\eta-\theta|$. Thus
\begin{equation}\label{eq:rot-compare}
 \widetilde\omega_1^\Om(t)\le \widetilde\omega_\infty^\Om(t)
 =\omega_\infty^\Om(t)
 =\sup_{x\in\R^n}\sup_{\substack{\theta,\eta\in\Sn\\|\eta-\theta|\le t}}
 |\Om(x,\eta)-\Om(x,\theta)|.
\end{equation}
Every kernel in $D_\infty$ has a representative with continuous angular sections. Hence the rotational $L^\infty$-Dini condition implies all the conclusions of Theorem~\ref{thm:dini}.

\Needspace{10\baselineskip}
In Theorem~\ref{thm:dini}, neither $\Om\in L^\infty(\R^n\times\Sn)$ nor the rotational $L^r$-Dini condition for any finite $r$ can replace the local $L^1$-Dini condition. The unweighted weak type $(1,1)$ bounds can fail even when a bounded kernel satisfies all these finite-exponent conditions at once.

\begin{theorem}\label{thm:rotation}
Let $n\ge2$, let $V\subset\Sn$ be a nonempty open spherical cap and let $L\ge0$ be an integer. There exist an open cap $W$ and a real function $\Phi\in C^\infty(\R^n\times\Sn)$ such that
\[
 \supp\Phi(x,\cdot)\subset W,\qquad
 \overline W\subset V,\qquad \overline W\cap(-\overline W)=\varnothing,
\]
\[
 |\Phi(x,\theta)|\le1,\qquad
 \lim_{|x|\to\infty}\sup_{\theta\in\Sn}|\Phi(x,\theta)|=0,
 \qquad \int_{\Sn}\Phi(x,\theta)P(\theta)\dd\sigma(\theta)=0
\]
for every polynomial $P$ of degree at most $L$. For every pair of real numbers $\alpha,\beta$ not both zero, set
\begin{equation}\label{eq:parity}
 \Om(x,\theta)=\alpha\Phi(x,\theta)+\beta\Phi(x,-\theta).
\end{equation}
For each such pair, the same variable kernel $\Om$ satisfies
\[
 \begin{gathered}
 \|\Om\|_{L^\infty(\R^n\times\Sn)}\le\max\{|\alpha|,|\beta|\},
 \qquad
 \int_0^1\omega_r^\Om(t)\frac{\dd t}{t}<\infty
 \quad(1\le r<\infty),\\[3pt]
 \int_0^1\widetilde\omega_1^\Om(t)\frac{\dd t}{t}
 =\int_0^1\omega_\infty^\Om(t)\frac{\dd t}{t}=\infty .
 \end{gathered}
\]
Neither $\TOm$ nor $\Ts$ is of weak type $(1,1)$. More precisely,
\begin{equation}\label{eq:parity-weak}
 \sup\left\{\|\TOm g\|_{1,\infty}:
 g\in C_c^\infty(\R^n),\quad \int_{\R^n}g\dd x=0,\quad
 \|g\|_{\HH(\R^n)}\le1\right\}=\infty .
\end{equation}
\end{theorem}

\begin{remark}
In \eqref{eq:parity}, the choice $(\alpha,\beta)=(1,-1)$ gives an odd kernel and $(1,1)$ gives an even kernel. Since
\[
 \|g\|_1\lesssim\|g\|_{\HH(\R^n)},\qquad |\TOm g|\le\Ts g,
\]
equation~\eqref{eq:parity-weak} rules out both weak type $(1,1)$ estimates in Question~(\ref{q:endpoint}) under the joint hypothesis $\Om\in L^\infty(\R^n\times\Sn)\cap\bigcap_{1\le r<\infty}D_r$. Taking $w=1$ also rules out the corresponding weighted assertion. Theorem~\ref{thm:upper} still gives the unweighted strong bounds for all $1<p<\infty$.
\end{remark}

Section~\ref{sec:upper} proves Theorem~\ref{thm:upper} and the necessity of the weight condition in \eqref{eq:positive}. Section~\ref{sec:tree} gives the even kernel in Theorem~\ref{thm:uniform}. Section~\ref{sec:dini} proves the weighted weak type $(1,1)$ estimate in Theorem~\ref{thm:dini}. Section~\ref{sec:rotation} constructs the kernels in Theorem~\ref{thm:rotation} and estimates their moduli of continuity. Section~\ref{sec:notes} proves the sharpness of the weight class in \eqref{eq:wq} and the relations among the Dini classes.

We write $\chi_E$ for the indicator of $E$ and use the real Hardy space $\HH(\R^n)$ with $(1,2)$- or $(1,\infty)$-atoms \cite{St}. In $A\lesssim B$ the implicit constant may depend on $n$, the stated exponents and fixed cutoff functions. In Sections~\ref{sec:upper} and~\ref{sec:dini} it may also depend on the indicated weight characteristics.

\section{Proof of Theorem~\ref{thm:upper}}\label{sec:upper}

For $\alpha\ge0$ we use the Luxemburg norm
\[
 \|g\|_{\La{\alpha}(\Sn)}
 =\inf\left\{\lambda>0:
 \int_{\Sn}\frac{|g|}{\lambda}
 \log^\alpha\!\left(\mathrm e+\frac{|g|}{\lambda}\right)\dd\sigma\le1\right\}.
\]
In particular, $\La{1}=\LL$. By monotone convergence as $\lambda\downarrow1$,
\[
 \|g\|_{\La{\alpha}(\Sn)}\le1
 \quad\Longrightarrow\quad
 \|g\|_1\le\int_{\Sn}|g|\log^\alpha(\mathrm e+|g|)\dd\sigma\le1 .
\]
If the integral is at most $B\ge1$, taking $\lambda=B$ gives $\|g\|_{\La{\alpha}(\Sn)}\le B$. Since $\log(\mathrm e+cs)\le(1+\log c)\log(\mathrm e+s)$ for $c\ge1$ and $s\ge0$, finiteness of the integral is equivalent to membership in $\La{\alpha}(\Sn)$.

Choose a Borel representative of $\Om$. For $u=\Om,\Om_{\mathrm{o}},\Om_{\mathrm{e}}$ and $a\ge0$,
\[
 \{\theta:\esssup_x|u(x,\theta)|>a\}
 =\bigcup_{m\ge1}\left\{\theta:\int_{B(0,m)}
       \chi_{\{|u(x,\theta)|>a\}}\dd x>0\right\}.
\]
Thus these essential suprema are measurable. By Fubini's theorem, outside one null set in $x$, all three sections have mean zero and satisfy
\[
 |u(x,\theta)|\le\esssup_z|u(z,\theta)|
\qquad(\sigma\text{-a.e. }\theta).
\]

We first take $f\in C_c^\infty(\R^n)$. Write $S=\Sn$.

Let $M$ be the centered Hardy--Littlewood maximal operator. For $\theta\in\Sn$ set
\[
 M_\theta f(x)=\sup_{s>0}\frac1{2s}\int_{-s}^s|f(x-r\theta)|\dd r,\qquad
 H_\theta^* f(x)=\sup_{s>0}\left|\int_{|r|>s}f(x-r\theta)\frac{\dd r}{r}\right|.
\]
If $w\in\overline A_p$, integration of the one-dimensional weighted estimates \cite{Gr,HLM} over $\theta^\perp$ gives, uniformly for almost every $\theta$,
\begin{equation}\label{eq:wline}
 \|M_\theta f\|_{p,w}+\|H_\theta^*f\|_{p,w}\lesssim\|f\|_{p,w}.
\end{equation}
For measurability in the line condition, take rational endpoints and use local orthonormal coordinates on $\theta^\perp$. Polar coordinates give $Mf\lesssim_n\int_S M_\theta f\dd\sigma(\theta)$, so $w\in A_p$ with controlled characteristic by the maximal theorem \cite[Theorem~7.1.9]{Gr}.
Write $T_{\mathrm{o}}$ for the operator associated with $\Om_{\mathrm{o}}$. Pairing $\theta$ with $-\theta$ as in \cite[Theorem~3]{CZ} gives
\begin{align*}
 T_{\mathrm{o}}^{\varepsilon} f(x)
 &=\frac{\omega}{2}\int_{\Sn}\Om_{\mathrm{o}}(x,\theta)
 \int_{|r|>\varepsilon}f(x-r\theta)\frac{\dd r}{r}\dd\sigma(\theta),\\
 \|T_{\mathrm{o}}^* f\|_{p,w}
 &\le\frac{\omega}{2}\int_{\Sn}\esssup_x|\Om_{\mathrm{o}}(x,\theta)|\,\|H_\theta^* f\|_{p,w}\dd\sigma(\theta)
 \lesssim\big\|\esssup_x|\Om_{\mathrm{o}}(x,\cdot)|\big\|_1\|f\|_{p,w} .
\end{align*}

For a mean-zero kernel let $|\Om(x,\theta)|\le H(x,\theta)$ almost everywhere, with $H$ measurable and $H(x,\cdot)\in L^1(S)$ for almost every $x$. We use $H=H(\theta)$ for the even part in (i) and $H(x,\theta)=|\Om(x,\theta)|$ in (ii).
Use $\widehat f(\xi)=\int_{\R^n}f(x)\mathrm e^{-\mathrm i x\cdot\xi}\dd x$. Choose a real radial $\eta_0\in C_c^\infty(B(0,2))$ equal to $1$ on $B(0,1)$. For $l,k\in\Z$ define
\begin{equation}\label{eq:mu}
 \begin{aligned}
 \widehat{P_l f}(\xi)&=\eta_0(2^{-l}\xi)\widehat f(\xi),\qquad
 \Delta_l f=P_l f-P_{l-1}f,\\
 (\mu_k^\theta*f)(x)&=\int_1^2 f(x-2^kr\theta)\frac{\dd r}{r}-(\log 2)P_{-k}f(x).
 \end{aligned}
\end{equation}
Then $\mu_k^\theta(\R^n)=0$, $\|\mu_k^\theta\|_{\mathrm{TV}}\lesssim1$ and $|P_l f|\lesssim Mf$ by rapid decay of the inverse Fourier transform of $\eta_0$.

Define
\[
 R(H)f(x)=\sup_{k\in\Z}\int_S H(x,\theta)\int_1^2
 |f(x-2^kr\theta)|\frac{\dd r}{r}\dd\sigma(\theta).
\]
For $2^m\le\varepsilon<2^{m+1}$ the part up to radius $2^{m+1}$ is bounded by $\omega R(H)f(x)$. Integrating in $\theta$ before taking the supremum gives
\[
 R(1)f\lesssim_n Mf,\qquad R(H)f(x)\le4\int_S H(x,\theta)M_\theta f(x)\dd\sigma(\theta).
\]
For fixed $x$ only finitely many further annuli meet the support of $f(x-\cdot)$. On each of them we use the full spherical cancellation before taking absolute values,
\[
 \int_{\Sn}\Om(x,\theta)\int_1^2 f(x-2^k r\theta)\frac{\dd r}{r}\dd\sigma(\theta)
 =\int_{\Sn}\Om(x,\theta)(\mu_k^\theta*f)(x)\dd\sigma(\theta).
\]
Since $\supp\widehat{\Delta_l f}\subset\{2^{l-1}\le|\xi|\le2^{l+1}\}$, Fourier inversion and finite overlap give
\[
 f=\sum_{j\in\Z}\Delta_{j-k} f,\qquad
 \sum_l\|\Delta_l f\|_\infty\lesssim\|\widehat f\|_1<\infty .
\]
Thus we may expand $f$ in each term of any finite sum over $k$. Put
\[
 S_j^\theta f(x)=\sup_{a,b\in\Z,\,a\le b}
 \left|\sum_{k=a}^b(\mu_k^\theta*\Delta_{j-k}f)(x)\right|.
\]
Taking the supremum after the subtraction in each full annulus gives
\begin{equation}\label{eq:decomp}
 \Ts f\le\omega\Big(R(H)f+\sum_j A_j(H)f\Big),\qquad
 A_j(H)f(x)=\int_S H(x,\theta)S_j^\theta f(x)\dd\sigma(\theta).
\end{equation}
Write $A_j=A_j(1)$.

\begin{lemma}\label{lem:bands}
Let $(u_l)_{l\in\Z}$ be a finitely supported sequence of Schwartz functions with $\supp\widehat u_l\subset\{2^{l-1}\le|\xi|\le2^{l+1}\}$. For $1<r<\infty$,
\[
 \left\|\sup_{a\le b}\left|\sum_{l=a}^b u_l\right|\right\|_r
 \lesssim_{n,r}\left\|\left(\sum_l|u_l|^2\right)^{1/2}\right\|_r .
\]
\end{lemma}

\begin{proof}
Put $u=\sum_l u_l$ and $V=(\sum_l|u_l|^2)^{1/2}$. Since $P_bu_l=u_l$ for $l\le b-1$ and $P_bu_l=0$ for $l\ge b+2$,
\[
 \sum_{l\le b}u_l=P_bu+(I-P_b)u_b-P_bu_{b+1},\qquad
 \sup_{a\le b}\left|\sum_{l=a}^bu_l\right|\lesssim Mu+V+MV.
\]
Let $\widetilde\Delta_l$ have multiplier $\widetilde\eta(2^{-l}\xi)$, where $\widetilde\eta$ is real, smooth, supported in $\{1/4<|\xi|<4\}$ and equal to $1$ on $\{1/2\le|\xi|\le2\}$. By the Littlewood--Paley inequality \cite[Theorem~6.1.2]{Gr},
\[
 |\langle u,g\rangle|
 =\left|\sum_l\langle u_l,\widetilde\Delta_l g\rangle\right|
 \le\|V\|_r\left\|\left(\sum_l|\widetilde\Delta_l g|^2\right)^{1/2}\right\|_{r'}
 \lesssim_{n,r}\|V\|_r\|g\|_{r'}.
\]
The result follows by duality and the $L^r$ boundedness of $M$.
\end{proof}

Restrict the supremum in $S_j^\theta$ to $-N\le a\le b\le N$ and denote the resulting operator by $S_{j,N}^\theta$. Since $l=j-k$ takes intervals to intervals, Lemma~\ref{lem:bands} gives
\begin{equation}\label{eq:unif}
 \begin{aligned}
 \|S_{j,N}^\theta f\|_r
 &\lesssim_{n,r}\left\|\left(\sum_{|k|\le N}
 |\mu_k^\theta*\Delta_{j-k}f|^2\right)^{1/2}\right\|_r\\
 &\lesssim_{n,r}\left\|\left(\sum_l
 \bigl(|M_\theta\Delta_l f|^2+|M\Delta_l f|^2\bigr)\right)^{1/2}\right\|_r
 \lesssim_{n,r}\|f\|_r .
 \end{aligned}
\end{equation}
Here $|\mu_k^\theta*h|\lesssim M_\theta h+Mh$. In the last step we used the Fefferman--Stein inequality \cite{FS} on each line parallel to $\theta$ and on $\R^n$, followed by the Littlewood--Paley inequality \cite[Theorems~5.6.6 and~6.1.2]{Gr}. The bound is uniform in $j,N,\theta$ and holds for $S_j^\theta$ by monotone convergence.

We use the Fourier transform method of Duoandikoetxea and Rubio de Francia \cite{DR}. For any $v\in\Sn$ the distribution of $|\theta\cdot v|$ under $\sigma$ has density
\begin{equation}\label{eq:slice}
 w_n(t)=\gamma_n(1-t^2)^{(n-3)/2}\quad(0<t<1),\qquad
 \gamma_n=\frac{2\Gamma(n/2)}{\sqrt{\pi}\Gamma((n-1)/2)},\qquad
 \int_0^1w_n(t)\dd t=1 .
\end{equation}
In particular, $w_n(t)\asymp_n1$ on $(0,1/2)$ also when $n=2$. For $2^{j-1}\le2^k|\xi|\le2^{j+1}$ and $t=|\theta\cdot\xi'|$ we have
\[
 \left|\widehat{\mu_k^\theta}(\xi)\right|
 =\left|\int_1^2\mathrm e^{-\mathrm i 2^k r\theta\cdot\xi}\frac{\dd r}{r}
 -(\log2)\eta_0(2^k\xi)\right|
 \lesssim\begin{cases}
 2^j,&j\le0,\\
 1,&j=1,\\
 (1+2^jt)^{-1},&j\ge2.
 \end{cases}
\]
For $j\le0$ subtract $1$ from both the exponential and $\eta_0$. For $j\ge2$ the cutoff vanishes and integration by parts in $r$ gives the last bound. In this case
\[
 \int_0^1\frac{w_n(t)}{(1+2^jt)^2}\dd t
 \lesssim_n 2^{-j}+2^{-2j}\int_{2^{-j}}^{1/2}\frac{\dd t}{t^2}
 +2^{-2j}\int_{1/2}^1 w_n(t)\dd t\lesssim_n2^{-j}.
\]
Thus for every $j$,
\begin{equation}\label{eq:mu-decay}
 \int_{\Sn}|\widehat{\mu_k^\theta}(\xi)|^2\dd\sigma(\theta)
 \lesssim_n 2^{-|j|}
 \qquad(2^{j-1}\le2^k|\xi|\le2^{j+1}).
\end{equation}
By Lemma~\ref{lem:bands}, Plancherel's theorem and finite overlap,
\begin{align*}
 \int_{\Sn}\|S_{j,N}^\theta f\|_2^2\dd\sigma(\theta)
 &\lesssim_n\sum_{|k|\le N}\int_{\R^n}|\widehat{\Delta_{j-k}f}(\xi)|^2
 \int_{\Sn}|\widehat{\mu_k^\theta}(\xi)|^2\dd\sigma(\theta)\dd\xi\\
 &\lesssim_n2^{-|j|}\sum_{|k|\le N}\|\Delta_{j-k}f\|_2^2
 \lesssim_n2^{-|j|}\|f\|_2^2 .
\end{align*}
For fixed $j,N$, the map $f\mapsto S_{j,N}^\theta f(x)$ is sublinear with target measure $\dd x\dd\sigma(\theta)$. The finite maximum is measurable and its estimates extend by density, since each summand is convolution with a kernel of uniformly bounded $L^1$ norm. For $p\ne2$ choose $1<r<\infty$ and $0<\lambda<1$ with
\[
 \frac1p=\frac{1-\lambda}{r}+\frac\lambda2 .
\]
Apply Marcinkiewicz interpolation \cite[Theorem~1.3.2]{Gr} to the $L^2$ estimate and the $L^r$ bound obtained by integrating \eqref{eq:unif} in $\theta$. Let $N\to\infty$ by monotone convergence. With $\delta=\lambda/2$ for $p\ne2$ and $\delta=1/2$ for $p=2$, we obtain
\begin{equation}\label{eq:Aj-Lp}
 \left\|\int_{\Sn}S_j^\theta f\dd\sigma(\theta)\right\|_p
 \le\left(\int_{\Sn}\|S_j^\theta f\|_p^p\dd\sigma(\theta)\right)^{1/p}
 \lesssim_{n,p}2^{-\delta|j|}\|f\|_p .
\end{equation}

Lemma~\ref{lem:bands} also holds in $L^r(v)$ for $1<r<\infty$ and $v\in A_r$. Indeed, finite signed sums of $\Delta_l$ or $\widetilde\Delta_l$ are uniformly bounded on $L^2$ by finite overlap. Their kernels satisfy
\[
 |\nabla^i K(y)|\lesssim\sum_l2^{l(n+i)}(1+2^l|y|)^{-n-2}
 \lesssim |y|^{-n-i}\qquad(i=0,1,\ y\ne0).
\]
The weighted Calder\'on--Zygmund estimates \cite{Hyt,HLM} and Khintchine's inequality give
\[
 \left\|\left(\sum_l|\Delta_l f|^2\right)^{1/2}\right\|_{r,v}
 \lesssim\|f\|_{r,v}.
\]
Apply the same bound to $\widetilde\Delta_l$ with $v^{1-r'}\in A_{r'}$. In the proof of Lemma~\ref{lem:bands} this gives
\[
 |\langle u,g\rangle|
 \le \|V\|_{r,v}\left\|\left(\sum_l|\widetilde\Delta_l g|^2\right)^{1/2}\right\|_{r',v^{1-r'}}
 \lesssim\|V\|_{r,v}\|g\|_{r',v^{1-r'}} .
\]
Duality and the boundedness of $M$ on $L^r(v)$ give the assertion.

We record two facts used below. By reverse H\"older \cite[Theorem~2.3]{HPR}, for some $a>1$ depending only on the dimension, $r$ and $[v]_{A_r}$,
\[
 \langle v^a\rangle_Q^{1/a}\lesssim\langle v\rangle_Q,\qquad
 \langle v^{-a/(r-1)}\rangle_Q^{1/a}\lesssim\langle v^{-1/(r-1)}\rangle_Q.
\]
Thus $v^a\in A_r$ and $v\in A_{1+(r-1)/a}$. The first inequality gives $v^a\in A_1$ for $v\in A_1$. On lines the same argument gives $v^a\in\overline A_r$ for $v\in\overline A_r$ with a common $a>1$.

For $U=R(H)$ or $A_j(H)$, or a finite positive sum of these operators, suppose $\|Uf\|_{r_0}\le C_0\|f\|_{r_0}$ and $\|Uf\|_{r_1,v}\le C_1\|f\|_{r_1,v}$, where $1<r_0,r_1<\infty$. Stein--Weiss interpolation \cite{SW} yields
\begin{equation}\label{eq:wparam}
 \frac1p=\frac{1-t}{r_0}+\frac t{r_1},\quad w=v^{tp/r_1}
 \quad\Longrightarrow\quad
 \|Uf\|_{p,w}\le C_0^{1-t}C_1^t\|f\|_{p,w}
 \quad(0<t<1).
\end{equation}
To linearize, first restrict to $|k|\le N$. For fixed $f$, choose the first maximizing interval at $(x,\theta)$ for $S_{j,N}^\theta$ and the first maximizing scale at $x$ for $R(H)$, and fix the phases realizing each absolute value. These finite choices are measurable. The linear operator attains the restricted expression at $f$ and is dominated in modulus by $U$ on every input. Its two extensions agree on the intersection by simultaneous approximation by smooth functions, first truncating size and support and then using the measure $(1+v)\dd x$. Interpolate and let $N\to\infty$ by monotone convergence.

\subsection{Proof of Theorem~\ref{thm:upper} (i)}

Take $w\in\overline A_p$ and $a>1$ with $w^a\in\overline A_p$. For $v=w,w^a$, the weighted form of Lemma~\ref{lem:bands} and the vector-valued maximal inequality \cite[Theorem~3.1(b)]{AJ} on lines and on $\R^n$ yield
\begin{equation}\label{eq:wuni}
 \|S_j^\theta f\|_{p,v}
 \lesssim\left\|\left(\sum_l (|M_\theta\Delta_l f|^2+|M\Delta_l f|^2)\right)^{1/2}\right\|_{p,v}
 \lesssim\|f\|_{p,v}
\end{equation}
uniformly in $j$ and almost every $\theta$, first for finite intervals as in \eqref{eq:unif} and then by monotone convergence. Interpolating the resulting bound for $A_j$ on $L^p(w^a)$ with \eqref{eq:Aj-Lp} at $t=1/a$ gives
\[
 \|A_j f\|_{p,w}\lesssim 2^{-\gamma|j|}\|f\|_{p,w},\qquad \gamma=(1-1/a)\delta>0.
\]
For the even part set $H(\theta)=\esssup_x|\Om_{\mathrm e}(x,\theta)|$. By homogeneity assume $\|H\|_{\LL}=1$. Split at $H=2^{\gamma|j|/2}$ and use \eqref{eq:wuni} on the upper level set. Then
\begin{align*}
 \sum_j\|A_j(H)f\|_{p,w}
 &\lesssim\sum_j\left(2^{-\gamma|j|/2}+\int_{\{H>2^{\gamma|j|/2}\}}H\dd\sigma\right)\|f\|_{p,w}\\
 &\lesssim\left(1+\int_S H\log(\mathrm e+H)\dd\sigma\right)\|f\|_{p,w}.
\end{align*}
Indeed, at most $C_\gamma\log(\mathrm e+H(\theta))$ integers occur at each $\theta$. Combining \eqref{eq:wline} for $R(H)$ with \eqref{eq:decomp} and restoring the norm gives the even estimate. Adding the odd estimate proves \eqref{eq:positive} on test functions.

\subsection{Proof of Theorem~\ref{thm:upper} (ii)}

First we show that, for $1<r<\infty$ and $v\in A_r$,
\begin{equation}\label{eq:wall}
 \|R(1)f\|_{r,v}+\sum_j\|A_j f\|_{r,v}\lesssim\|f\|_{r,v}.
\end{equation}
Since $R(1)f\lesssim Mf$, we need only estimate $A_{j,N}f=\int_S S_{j,N}^\theta f\dd\sigma$. Let $\psi$ be the convolution kernel of $\Delta_0$, $\psi_h(y)=h^{-n}\psi(y/h)$, and set
\[
 D=2^k,\qquad h=2^{k-j},\qquad L=\max(D,h),\qquad K_k^\theta=\mu_k^\theta*\psi_h .
\]
For $J_D(y)=D^{-n}(1+|y|/D)^{-n-3}$, polar coordinates and \eqref{eq:mu} give $\int_S|\mu_k^\theta|\dd\sigma(\theta)\lesssim J_D(y)\dd y$ as measures. Since $|\nabla^i\psi_h|\lesssim h^{-i}J_h$,
\[
 \int_S|\nabla^i K_k^\theta(y)|\dd\sigma(\theta)
 \lesssim h^{-i}(J_D*J_h)(y)\lesssim h^{-i}J_L(y)\qquad(i=0,1).
\]
For $|y|\le 4L$ use the supremum of the larger-scale factor. Otherwise split the convolution according to $|z|\ge |y|/2$ or $|y-z|\ge |y|/2$ and integrate the other factor. Since $L/h=2^{j_+}$, $j_+=\max(j,0)$, summation over the dyadic values of $L$ gives
\[
 \sum_k\int_S|\nabla^i K_k^\theta(y)|\dd\sigma(\theta)\lesssim 2^{ij_+}|y|^{-n-i}.
\]
Using the size bound and the gradient bound on the segment from $y$ to $y-z$, we obtain for $2|z|\le |y|$,
\[
 \sum_k\int_S|K_k^\theta(y-z)-K_k^\theta(y)|\dd\sigma(\theta)
 \lesssim |y|^{-n}\min\{1,2^{j_+}|z|/|y|\}.
\]

Choose $1<c<r$ with $v\in A_{r/c}$ and put $M_c f=(M(|f|^c))^{1/c}$. For $B=B(x_B,\rho)$, write $f_1=f\chi_{4B}$, $f_2=f-f_1$. By \eqref{eq:Aj-Lp} at $p=c$,
\[
 \langle A_{j,N}f_1\rangle_B\le |B|^{-1/c}\|A_{j,N}f_1\|_c
 \lesssim\langle |f|^c\rangle_{4B}^{1/c}\lesssim\inf_B M_c f.
\]
For $x\in B$ the kernel difference bound on $2^{m+1}B\setminus2^mB$ gives
\begin{align*}
 |A_{j,N}f_2(x)-A_{j,N}f_2(x_B)|
 &\le \int_{(4B)^c}|f(u)|\sum_k\int_S|K_k^\theta(x-u)-K_k^\theta(x_B-u)|\dd\sigma\dd u\\
 &\lesssim\sum_{m\ge2}\min(1,2^{j_+-m})\langle|f|\rangle_{2^{m+1}B}
 \lesssim(1+j_+)\inf_B Mf .
\end{align*}
Taking twice the mean deviation from $A_{j,N}f_2(x_B)$ bounds the mean oscillation. For $M^\#g(x)=\sup_{B\ni x}\langle|g-\langle g\rangle_B|\rangle_B$ we obtain
\[
 M^\#(A_{j,N}f)\lesssim(1+j_+)M_cf .
\]
For finite $N$ the function $A_{j,N}f$ decays rapidly. The weighted Fefferman--Stein inequality \cite[(3.2)]{Le} and $v\in A_{r/c}$ give
\[
 \|A_{j,N}f\|_{r,v}\lesssim\|M^\#(A_{j,N}f)\|_{r,v}
 \lesssim (1+j_+)\|M_cf\|_{r,v}\lesssim (1+j_+)\|f\|_{r,v}.
\]
Apply this with $v^a\in A_r$ for some $a>1$, interpolate with \eqref{eq:Aj-Lp} at $t=1/a$ and let $N\to\infty$. With $\delta_r$ denoting the decay exponent there for $p=r$,
\[
 \|A_jf\|_{r,v}\lesssim (1+j_+)^{1/a}2^{-(1-1/a)\delta_r|j|}\|f\|_{r,v}.
\]
Summation proves \eqref{eq:wall}.

We now allow the angular sets to depend on $x$. For measurable $E\subset\R^n\times S$ put
\[
E_x=\{\theta:(x,\theta)\in E\},\quad m=\esssup_x\sigma(E_x),\quad
  U_E f=R(\chi_E)f+\sum_j A_j(\chi_E)f .
\]
Fix $u>\max\{n,p\}$. By H\"older's inequality on $E_x$ and \eqref{eq:Aj-Lp},
\[
\|A_j(\chi_E)f\|_u
  \le m^{1-1/u}\left(\int_S\|S_j^\theta f\|_u^u\dd\sigma(\theta)\right)^{1/u}
  \lesssim m^{1-1/u}2^{-\delta_u|j|}\|f\|_u .
\]
To gain a power of $m$, let $F_I(x,\theta)$ be the sum defining $S_{j,N}^\theta$ over the interval $I$. For $l=j-k$ set $G_l=2^{-l}\nabla\Delta_l f$. The angular derivative of the $k$th summand is
\[
\nabla_S(\mu_k^\theta*\Delta_l f)(x)
  =-2^j(I_n-\theta\theta^{\mathsf T})\int_1^2 G_l(x-2^kr\theta)\dd r .
\]
Here $I_n$ is the identity matrix. These terms have the same frequency supports as in Lemma~\ref{lem:bands}. Applying that lemma componentwise and arguing as in \eqref{eq:unif} gives, uniformly in $\theta$ and $N$,
\[
\left\|\sup_I|\nabla_S F_I(\cdot,\theta)|\right\|_u
  \lesssim 2^j\left\|\left(\sum_l (M_\theta |G_l|)^2\right)^{1/2}\right\|_u
  \lesssim 2^j\|f\|_u .
\]
Indeed, the multipliers defining $G_l$ are dilates of one smooth function supported in an annulus, so the same Littlewood--Paley estimate applies. Apply $W^{1,u}(S)\hookrightarrow L^\infty(S)$ to each $F_I(x,\cdot)$, move $\sup_I$ inside the two angular integrals and use Fubini and \eqref{eq:unif}. Letting $N\to\infty$ gives
\[
\|A_j(\chi_E)f\|_u
  \le m\left\|\sup_{\theta\in S}S_j^\theta f\right\|_u
  \lesssim m(1+2^j)\|f\|_u .
\]
Take the geometric mean of the two bounds with exponents $1-\varepsilon,\varepsilon$, where $0<\varepsilon<\delta_u/(1+\delta_u)$. Thus
\[
\sum_j\|A_j(\chi_E)f\|_u
  \lesssim m^\alpha\sum_j 2^{-((1-\varepsilon)\delta_u-\varepsilon)|j|}\|f\|_u
  \lesssim m^\alpha\|f\|_u,\qquad
  \alpha=1-\frac1u+\frac{\varepsilon}{u}.
\]
For $0\le g\in C_c^\infty$, \eqref{eq:mu} and singleton intervals in $S_j^\theta$ give
\[
R(\chi_E)g\lesssim m Mg+\sum_j A_j(\chi_E)g .
\]
Apply this to $g=(|f|^2+\eta^2)^{1/2}-\eta\uparrow|f|$ as $\eta\downarrow0$. Since $m\le m^\alpha$, we obtain $\|U_E f\|_u\lesssim m^\alpha\|f\|_u$.

 Set $r_*=p/q'$ and suppose $w\in A_{r_*}$. For $r$ near $r_*$ put
\[
a=\frac{u-r}{u-p},\qquad t=\frac{r}{ap},\qquad
  \frac{1-t}{u}+\frac tr=\frac1p,\qquad (w^a)^{tp/r}=w .
\]
Choose $u$ so large that $w^a\in A_{r_*}$ at $r=r_*$ by reverse H\"older. At this value of $r$,
\[
(1-t)\alpha>(1-t)(1-1/u)
  =\frac{(p-r_*)(u-1)}{p(u-r_*)}\ge\frac{p-r_*}{p}=\frac1q .
\]
Fix $r_*<r<p$ sufficiently close to $r_*$ that $\beta=(1-t)\alpha>1/q$. Then $r>1$ even for $p=q'$, and $w^a\in A_r$ since $a$ decreases with $r$. By \eqref{eq:wall}, $\|U_E f\|_{r,w^a}\lesssim\|f\|_{r,w^a}$. Interpolate finite sums by \eqref{eq:wparam} and use monotone convergence to obtain
\[
\|U_E f\|_{p,w}\lesssim m^\beta\|f\|_{p,w}.
\]
In (ii) put $H(x,\theta)=|\Om(x,\theta)|$ and normalize $\esssup_x\|H(x,\cdot)\|_{L^{q,\infty}(S)}=1$. For $l\ge0$ let $E_l=\{(x,\theta):2^l<H(x,\theta)\le2^{l+1}\}$. Then $\esssup_x\sigma((E_l)_x)\le2^{-ql}$. Since $H\le1+\sum_{l\ge0}2^{l+1}\chi_{E_l}$, \eqref{eq:decomp} gives
\[
\|\Ts f\|_{p,w}
  \lesssim\left(1+\sum_{l\ge0}2^{l(1-q\beta)}\right)\|f\|_{p,w}
  \lesssim\|f\|_{p,w}.
\]
Homogeneity gives \eqref{eq:wq} on test functions.

 To pass to general $f$, put $K=B(0,R)$, $\rho_k=\min(1,R2^{-k})$ and
\[
B_k(H)g(x)=\int_S H(x,\theta)\int_1^2 g(x-2^kr\theta)\frac{\dd r}{r}\dd\sigma(\theta).
\]
First let $H=H(\theta)\in L^1(S)$ be nonnegative. For $w\in\overline A_p$, or for $H=1$ and any $w\in A_p$, choose $\lambda>1$ with $w^\lambda$ in the same class. The bounds for $R(H)$ give $\|B_k(H)g\|_{p,w^\lambda}\lesssim\|H\|_1\|g\|_{p,w^\lambda}$. Since $\int_1^2\chi_K(z+2^kr\theta)\dd r/r\le2\rho_k$, H\"older and Fubini give
\[
\|\chi_K B_k(H)g\|_p^p
  \le ((\log 2)\|H\|_1)^{p-1}\int_K B_k(H)(|g|^p)(x)\dd x
  \lesssim \|H\|_1^p\rho_k\|g\|_p^p .
\]
Interpolation at $1/\lambda$ yields
\[
\|\chi_K B_k(H)g\|_{p,w}\lesssim \|H\|_1\rho_k^\delta\|g\|_{p,w},
  \qquad \delta=(1-1/\lambda)/p>0 .
\]
This applies in (i) with $H(\theta)=\esssup_x|\Om(x,\theta)|$. In (ii), $w\in A_{p/q'}\subset A_p$. Domination by $B_k(1)|g|$ and by $U_E g$ gives, for $1/(q\beta)<\tau<1$,
\[
\|\chi_K B_k(\chi_E)g\|_{p,w}
  \lesssim\min(\rho_k^\delta,m^\beta)\|g\|_{p,w}
  \le \rho_k^{\delta(1-\tau)}m^{\beta\tau}\|g\|_{p,w}.
\]
Summing over the sets $E_l$ as above gives the decay $\rho_k^{\delta(1-\tau)}$ for $B_k(|\Om|)$ since $q\beta\tau>1$. These positive integral bounds extend to $g=|f|$ by Fatou's lemma, using nonnegative smooth approximants converging in $L^p(w)$ and almost everywhere. For each $x$ the exceptional set pulls back to a null set in $(r,\theta)$ by polar coordinates. Summing over $2^{k+1}>a$ gives, for either part and all $a>0$,
\begin{equation}\label{eq:absolute}
 \left\|\chi_K\int_{|y|>a}
 \frac{|\Om(\cdot,y')f(\cdot-y)|}{|y|^n}\dd y\right\|_{p,w}
 \lesssim_{a,K,\Om,p,w}\|f\|_{p,w}.
\end{equation}
Take $R=m$, $a=1/m$ for $m\in\N$. On a common set of full measure all positive truncations converge absolutely and depend continuously on the radius. Thus rational radii suffice in $\Ts$. For $f_i\in C_c^\infty$ with $\sum_i\|f_i-f\|_{p,w}<\infty$, \eqref{eq:absolute} gives
\[
 \sum_i\Big\|\chi_{B(0,m)}\sup_{\varepsilon\ge1/m}
 |\TOm^\varepsilon(f_i-f)|\Big\|_{p,w}<\infty,\qquad
 \Ts f\le\liminf_i\Ts f_i\quad\text{a.e.}
\]
Fatou's lemma proves both estimates. For $g\in C_c^\infty$ the limit at zero exists by cancellation and $|g(x-y)-g(x)|\le\|\nabla g\|_\infty |y|$. Hence
\[
 \left\|\lim_{m\to\infty}\sup_{0<a,b<1/m}
 |\TOm^a f-\TOm^b f|\right\|_{p,w}\le2\|\Ts(f-g)\|_{p,w}
 \lesssim_{\Om,p,w}\|f-g\|_{p,w}.
\]
Density gives convergence almost everywhere. Since $|\TOm^\varepsilon f-\TOm f|\le2\Ts f$, dominated convergence gives the $L^p(w)$ limit.

\subsection{Necessity of the weight condition in Theorem~\ref{thm:upper} (i)}

Suppose \eqref{eq:positive} holds uniformly for odd convolution kernels on $C_c^\infty$. Fix $\theta\in S$ and shrink caps $C$ to $\theta$ with $C\cap(-C)=\varnothing$. For each $\varepsilon>0$ continuity of the radial integral in the direction gives
\[
 \Om_C=\frac{\chi_C-\chi_{-C}}{\sigma(C)},\qquad
 \|\Om_C\|_1=2,\qquad
 T_{\Om_C}^\varepsilon f(x)\longrightarrow\omega\int_{|r|>\varepsilon} f(x-r\theta)\frac{\dd r}{r}.
\]
Fatou's lemma bounds the last integral on $L^p(w)$ uniformly in $\theta,\varepsilon$. Take a rational interval $I$, $L=|I|$, $J=I+2L$, $\varepsilon=L/2$. For $h\in C_c^\infty(\theta^\perp)$ and $0\le\varphi\in C_c^\infty(I)$ put $f(z+s\theta)=h(z)\varphi(s)$. For $s\in J$ the modulus of the integral is at least $|h(z)|\langle\varphi\rangle_I/3$ since $L\le s-t\le3L$ on $I$. Thus
\[
 \langle\varphi\rangle_I^p\int_{\theta^\perp}|h(z)|^p\int_J w(z+s\theta)\dd s\dd z
 \lesssim\int_{\theta^\perp}|h(z)|^p\int_I\varphi(s)^p w(z+s\theta)\dd s\dd z .
\]
Localizing $h$ to shrinking balls and applying Lebesgue differentiation gives, for $u(s)=w(z+s\theta)$ on almost every line,
\[
 u(J)\langle\varphi\rangle_I^p\lesssim\int_I\varphi^p u\dd s .
\]
Use countable uniformly dense sets of nonnegative tests on all rational intervals, also interchanging $I,J$, and extend by uniform approximation on each interval. Reversing the test and letting smooth cutoffs tend to $\chi_J$ gives $u(I)\lesssim u(J)$. By weighted duality,
\[
 \left(\int_Iu^{-1/(p-1)}\dd s\right)^{1/p'}
 =\sup_{0\ne\varphi\in C_c(I)}\frac{|\int_I\varphi\dd s|}{\|\varphi\|_{L^p(I,u\dd s)}}
 \lesssim |I|u(I)^{-1/p}.
\]
Approximating arbitrary intervals gives $[u]_{A_p(\R)}\lesssim1$ uniformly. Thus $w\in\overline A_p$.

\section{Proof of Theorem~\ref{thm:uniform}}\label{sec:tree}

Fix a nonzero $\beta\in C_c^\infty(1,2)$ with $\beta\ge0$. With $w_n$ as in \eqref{eq:slice}, put
\[
 q_k(t)=\frac{\mathrm e^k}{k}\beta(\mathrm e^k t),\qquad
 \bar q_k=\int_0^1 q_k(t)w_n(t)\dd t,\qquad
 b_k(\theta)=q_k(|\theta_1|)-\bar q_k \quad(k\ge1).
\]
Since $\supp q_k\subset(\mathrm e^{-k},2\mathrm e^{-k})$, $b_k$ is smooth, even and of mean zero. The substitution $u=\mathrm e^k t$ gives
\begin{equation}\label{eq:mass}
 \begin{aligned}
 \bar q_k &= \frac1k\int_1^2 \beta(u)w_n(\mathrm e^{-k}u)\dd u\lesssim_n k^{-1},\\
 \int_0^1 q_k(t)\log(1/t)w_n(t)\dd t
 &=\int_1^2\beta(u)\Big(1-\frac{\log u}{k}\Big)w_n(\mathrm e^{-k}u)\dd u\\
 &\longrightarrow \gamma_n\int_1^2\beta(u)\dd u>0 .
 \end{aligned}
\end{equation}
As $\|q_k\|_\infty\le\mathrm e^k\|\beta\|_\infty/k$,
\[
 \int_0^1 q_k(t)\log(\mathrm e+q_k(t))w_n(t)\dd t\lesssim k\bar q_k\lesssim_n1,
 \qquad \sup_{k\ge1}\|b_k\|_{\LL(\Sn)}<\infty.
\]

For a smooth even mean-zero kernel $b$ and $f\in\mathcal S(\R^n)$ we have $(T_bf)^\wedge(\xi)=m_b(\xi/|\xi|)\widehat f(\xi)$, where
\begin{equation}\label{eq:symbol}
  m_b(v)=\omega\int_{\Sn}b(\theta)\log\frac{1}{|\theta\cdot v|}\dd\sigma(\theta)
  \qquad(v=\xi/|\xi|,\ \xi\ne0).
\end{equation}
Indeed, insert $\mathrm e^{-\lambda |y|}$ with $\lambda>0$ into the kernel. Pair $\theta$ and $-\theta$ and use cancellation to subtract $\cos(r|\xi|)$. Differentiation in the cosine frequency and integration back give
\[
 \int_0^\infty\mathrm e^{-\lambda r}
 [\cos(r\theta\cdot\xi)-\cos(r|\xi|)]\frac{\dd r}{r}
 =\frac12\log\frac{\lambda^2+|\xi|^2}{\lambda^2+(\theta\cdot\xi)^2}
 \uparrow\log\frac1{|\theta\cdot v|}\quad(\lambda\downarrow0).
\]
For fixed $\lambda>0$ the bound $C\min(r^2|\xi|^2,1)$ for the cosine difference justifies Fourier inversion and Fubini. By \eqref{eq:slice},
\[
 \int_{\Sn}\log\frac1{|\theta\cdot v|}\dd\sigma(\theta)
 =\int_0^1\log(1/t)w_n(t)\dd t<\infty.
\]
Thus $C_n\|b\|_\infty|\widehat f(\xi)|$ dominates the frequency integrand. In physical space subtract $f(x)$ for $|y|<1$ and use rapid decay at infinity. Dominated convergence gives \eqref{eq:symbol}. Rotating the integral so that $v$ becomes $e_1$ transfers the rotation to $b$, proving continuity of $m_b$.

By \eqref{eq:mass} and \eqref{eq:symbol},
\[
 m_{b_k}(e_1)\longrightarrow\omega\gamma_n\int_1^2\beta(u)\dd u>0.
\]
For $v=(v_1,v_\perp)\ne\pm e_1$ on $\Sn$ write $\theta=(\pm t,\sqrt{1-t^2}\,\varphi)$, $\varphi\in S^{n-2}$. Take $t>0$ so small that $t|v_1|\le|v_\perp|/8$ and $\sqrt{1-t^2}\ge3/4$. If $n=2$ then $|\theta\cdot v|\ge |v_\perp|/2$. For $n\ge3$ the variable $u=\varphi\cdot v_\perp/|v_\perp|$ has density $\frac12 w_{n-1}(|u|)$ on $(-1,1)$, and
\[
 |\theta\cdot v|=\sqrt{1-t^2}|v_\perp|\,|u-u_\pm(t)|,\qquad
 u_\pm(t)=\frac{\mp tv_1}{\sqrt{1-t^2}|v_\perp|},\qquad |u_\pm(t)|\le1/6 .
\]
On $|u|\ge1/2$ we have $|\theta\cdot v|\ge|v_\perp|/4$. On $|u|<1/2$ the density is bounded and $\int_{-1}^1|\log |s||\dd s<\infty$. Thus the slice average of the logarithm is bounded by $C_{n,v}$ uniformly in small $t$. For large $k$ this gives $|m_{b_k}(v)|\lesssim_{n,v}\bar q_k\to0$. Choose $k_0$ so that $m_{b_k}(e_1)$ exceeds half its limit for $k\ge k_0$. Dividing each such $b_k$ by $m_{b_k}(e_1)$ and retaining the notation, we obtain
\begin{equation}\label{eq:spikes}
 \begin{gathered}
 m_{b_k}(e_1)=1,\qquad m_{b_k}(v)\longrightarrow0\quad(v\in\Sn\setminus\{\pm e_1\}),\\
 \sup_{k\ge k_0}\|b_k\|_{\LL(\Sn)}<\infty.
 \end{gathered}
\end{equation}

\begin{lemma}\label{lem:treetest}
Let $Q=(0,1)^n$. For each integer $d\ge24$ put $N=2^d-1$. There are kernels $\Om_1,\ldots,\Om_N$ from \eqref{eq:spikes} and a real mean-zero $f_d\in C_c^\infty(Q)$ such that, with $T_i=T_{\Om_i}$ and $c=1/25$,
\begin{equation}\label{eq:treegoal}
  \|f_d\|_p\le C_p\sqrt d\quad(1\le p<\infty),\qquad
  \Big|\Big\{x\in Q:\max_{1\le i\le N}|T_i f_d(x)|>cd\Big\}\Big|>c.
\end{equation}
\end{lemma}

\begin{proof}
Put $\tau=(100N)^{-1}$. Choose the kernels and directions in the order $i=N,\ldots,1$. Given $v_{i+1},\ldots,v_N\ne\pm e_1$, choose $\Om_i=b_k$ by \eqref{eq:spikes} so that its multiplier $m_i$ satisfies $|m_i(v_j)|<\tau$ for $j>i$. By continuity at $e_1$, take $v_i\ne\pm e_1$ so close to $e_1$ that $|m_\ell(v_i)-1|<\tau$ for $i\le\ell\le N$. Hence
\begin{equation}\label{eq:tri}
 |m_i(v_j)-1|<\tau\quad(j\le i),\qquad |m_i(v_j)|<\tau\quad(j>i).
\end{equation}

Number the vertices of a perfect binary tree of $d$ levels recursively, placing the left subtree before its parent and the right subtree after it \cite{K,LMP}. Construct the functions level by level, starting with $E_{\rm root}=Q$. Write $S_0=0$ and let $S_r$ be the sum of the functions on the first $r$ levels. Fix a real $\psi_0\in C_c^\infty(Q)$ of integral one. At vertex $j$ on level $r$ take
\[
 B_j\in C_c^\infty(E_j),\qquad 0\le B_j\le1,\qquad
 \int_{E_j}B_j\dd x\ge\tfrac9{10}|E_j|,\qquad F_j(x)=B_j(x)\cos(L_jv_j\cdot x).
\]
We take $B_j=0$ if $E_j$ is empty. With $E_j,B_j,S_{r-1}$ fixed, choose $L_j>0$ to satisfy the following three requirements.

First, require $\int_Q |F_j|\dd x\ge |E_j|/2$. Indeed, by trigonometric approximation of $|\cos u|$ and the Riemann--Lebesgue lemma,
\[
 \lim_{L_j\to\infty}\int_Q|F_j|\dd x
 =\frac2\pi\int_{E_j}B_j\dd x\ge\frac9{5\pi}|E_j|.
\]

Second, require
\[
 \int_{E_j}\cosh\frac{S_{r-1}+F_j}{\sqrt d}\dd x
 \le \mathrm e^{1/(2d)}\int_{E_j}\cosh\frac{S_{r-1}}{\sqrt d}\dd x+\frac1{dN}.
\]
For either sign, uniform polynomial approximation of $\exp(\pm t/\sqrt d)$ on $[-1,1]$ and the Riemann--Lebesgue lemma give
\begin{align*}
 \lim_{L_j\to\infty}\int_{E_j}\mathrm e^{\pm(S_{r-1}+F_j)/\sqrt d}\dd x
 &=\int_{E_j}\mathrm e^{\pm S_{r-1}/\sqrt d}
 \left(\frac1{2\pi}\int_0^{2\pi}\cosh\frac{B_j(x)\cos u}{\sqrt d}\dd u\right)\dd x\\
 &\le\mathrm e^{1/(2d)}\int_{E_j}\mathrm e^{\pm S_{r-1}/\sqrt d}\dd x,
\end{align*}
using symmetry in $u$ and $\cosh t\le\mathrm e^{t^2/2}$.

Finally, put $c_j=\int_Q F_j\dd x$ and require for $1\le i\le N$ that
\[
 \|T_iF_j-m_i(v_j)F_j\|_\infty<\tau,\qquad
 |c_j|(1+\|\psi_0\|_\infty+\|T_i\psi_0\|_\infty)<\tau.
\]
The Riemann--Lebesgue lemma gives $c_j\to0$, and \eqref{eq:symbol} yields $\|T_i\psi_0\|_\infty<\infty$. By Fourier inversion and $m_i(-v_j)=m_i(v_j)$,
\begin{align*}
 \|T_iF_j-m_i(v_j)F_j\|_\infty
 &\le\frac1{2(2\pi)^n}\sum_{\pm}\int_{\R^n}
 \left|m_i\!\left(\frac{\xi\pm L_jv_j}{|\xi\pm L_jv_j|}\right)-m_i(v_j)\right|
 |\widehat B_j(\xi)|\dd\xi\\
 &\longrightarrow0.
\end{align*}
Indeed $m_i$ is continuous and $\widehat B_j\in L^1$. Thus all requirements hold for sufficiently large $L_j$. Once $L_j$ is fixed, for $r<d$ define the two child cells by
\[
 E_{j,\rm left}=\{x\in E_j:\cos(L_jv_j\cdot x)<0\},\qquad
 E_{j,\rm right}=\{x\in E_j:\cos(L_jv_j\cdot x)>0\}.
\]

The cells on each level partition $Q$ up to a null set. For any fixed $x$, the nonzero $F_j(x)$ lie on one branch. If $F_j(x)>0$, all its descendants on this branch have larger indices. If $F_j(x)<0$, they have smaller indices. Thus the positive terms precede the negative ones in numerical order. With $P=\sum_j(F_j(x))_+$ and $B=\sum_j(F_j(x))_-$,
\begin{equation}\label{eq:order}
 \max_{1\le i\le N}\Big|\sum_{j\le i}F_j(x)\Big|
 \ge\max(P,|P-B|)\ge\frac{P+B}{3}=\frac13\sum_{j=1}^N|F_j(x)|.
\end{equation}
Set $V=\sum_j|F_j|$. By the first requirement and disjointness on each level,
\[
 V\le d,\qquad
 \frac d2\le\int_Q V\dd x\le\frac d4+\frac{3d}4|\{V>d/4\}|,\qquad
 |\{V>d/4\}|\ge\frac13 .
\]
Summing the second requirement on level $r$ and iterating from $S_0=0$ gives
\begin{equation}\label{eq:exp}
 \begin{aligned}
 \int_Q\cosh\frac{S_r}{\sqrt d}\dd x
 &\le \mathrm e^{1/(2d)}\int_Q\cosh\frac{S_{r-1}}{\sqrt d}\dd x+\frac1d,\\
 \int_Q\cosh\frac{S_d}{\sqrt d}\dd x
 &\le\mathrm e^{1/2}+\frac1d\sum_{r=0}^{d-1}\mathrm e^{r/(2d)}
 \le2\mathrm e^{1/2}.
 \end{aligned}
\end{equation}
Since $|t|^p\le C_p\cosh t$, we obtain $\|S_d\|_p\lesssim_p\sqrt d$ for every $1\le p<\infty$. Now put
\[
 f_d=S_d-\Big(\sum_{j=1}^Nc_j\Big)\psi_0.
\]
Then $f_d$ is real, smooth and compactly supported in $Q$, with $\int_Q f_d\dd x=0$ and $\|f_d-S_d\|_\infty\le N\tau$. The third requirement and \eqref{eq:tri} give
\[
 \Big\|T_i f_d-\sum_{j\le i}F_j\Big\|_\infty
 \le\sum_{j=1}^N\big(\tau+\tau\|F_j\|_\infty+|c_j|\|T_i\psi_0\|_\infty\big)
 \le 3N\tau<1.
\]
Thus on $\{V>d/4\}$, \eqref{eq:order} yields
\[
 \max_{1\le i\le N}|T_i f_d(x)|\ge V(x)/3-1>d/12-1\ge d/24.
\]
This proves \eqref{eq:treegoal}.
\end{proof}

\begin{proof}[Proof of Theorem~\ref{thm:uniform}]
For each $d\ge24$ let $\Om_{d,i},T_{d,i},f_d$ be as in Lemma~\ref{lem:treetest}. Partition the level set in \eqref{eq:treegoal} according to the first index exceeding the threshold,
\[
 A_{d,i}=\{y\in Q:|T_{d,i}f_d(y)|>cd,\ |T_{d,j}f_d(y)|\le cd\ (j<i)\}.
\]
The sets are Borel since each $T_{d,i}f_d$ is continuous by \eqref{eq:symbol}. By inner regularity choose compact $K_{d,i}\subset A_{d,i}$ with $\sum_i|K_{d,i}|>c/2$. For fixed $d$ the nonempty compact sets are finitely many and disjoint. Choose $\zeta_{d,i}\in C_c^\infty(Q)$ with disjoint supports, $0\le\zeta_{d,i}\le1$ and $\zeta_{d,i}=1$ on $K_{d,i}$. Put $z_d=3de_1$ and set
\begin{equation}\label{eq:glue}
 \Om(x,\theta)=\sum_{d\ge24}d^{-1/4}\sum_{i=1}^{2^d-1}
 \zeta_{d,i}(x-z_d)\Om_{d,i}(\theta).
\end{equation}
This sum is locally finite, with at most one nonzero term at each $x$. Hence $\Om$ is smooth, real, even and of mean zero. By \eqref{eq:spikes} and \eqref{eq:glue},
\[
 \|\Om(x,\cdot)\|_{\LL(\Sn)}
 \le d^{-1/4}\max_i\|\Om_{d,i}\|_{\LL(\Sn)}
 \lesssim_n d^{-1/4}\qquad(x\in z_d+Q).
\]
The kernel vanishes outside these cubes, so the $\LL$ norm of its sections tends to zero at infinity. For $g_d(x)=f_d(x-z_d)$ we have
\[
 \int_{\R^n}g_d\dd x=0,\qquad \|g_d\|_p\le C_p\sqrt d,\qquad
 \|g_d\|_{\HH(\R^n)}\lesssim_n\|g_d\|_2\lesssim\sqrt d,
\]
since $g_d/\|g_d\|_2$ is a $(1,2)$-atom on a unit cube. By \eqref{eq:glue},
\[
 |\TOm g_d(z_d+y)|=d^{-1/4}|T_{d,i}f_d(y)|>cd^{3/4}\quad(y\in K_{d,i}),
 \qquad \sum_i|K_{d,i}|>c/2.
\]
Consequently, for this fixed $\Om$ and every $1\le p<\infty$,
\[
 \frac{\|\TOm g_d\|_{L^{p,\infty}(\R^n)}}{\|g_d\|_{L^p(\R^n)}}\gtrsim_p d^{1/4},
 \qquad
 \frac{\|\TOm g_d\|_{L^{1,\infty}(\R^n)}}{\|g_d\|_{\HH(\R^n)}}\gtrsim_n d^{1/4}.
\]
Letting $d\to\infty$ proves the theorem.
\end{proof}

\section{Proof of Theorem~\ref{thm:dini}}\label{sec:dini}

Fix $w\in A_1(\R^n)$. The implicit constants below depend only on $n$ and $[w]_{A_1}$. We first bound the kernel by the Dini integral in \eqref{eq:localdini}. Put
\[
 a_t(x,\theta)=\sup_{\substack{\eta\in\Sn\\|\eta-\theta|\le t}}
 |\Om(x,\eta)-\Om(x,\theta)|.
\]
The strict superlevel sets of $a_t$ are projections of Borel sets, so $a_t$ is universally measurable. If $|\eta-\zeta|\le1/4$, then $|\Om(x,\eta)-\Om(x,\zeta)|\le2a_{1/2}(x,\theta)$ whenever $|\theta-\eta|\le1/4$. Averaging in $\theta$ over this cap gives
\[
 |\Om(x,\eta)-\Om(x,\zeta)|
 \lesssim_n \int_{\Sn}a_{1/2}(x,\theta)\dd\sigma(\theta)
 \le\widetilde\omega_1^\Om(1/2).
\]
Subdivide a shortest great-circle arc into $13$ equal parts. Each chord has length at most $\pi/13<1/4$, so the same bound holds for arbitrary $\eta,\zeta$. By cancellation and monotonicity, for a.e.\ $x$,
\begin{equation}\label{eq:dini-bdd}
 \sup_{\eta\in\Sn}|\Om(x,\eta)|
 \le\sup_{\eta,\zeta\in\Sn}|\Om(x,\eta)-\Om(x,\zeta)|
 \lesssim_n\widetilde\omega_1^\Om(1/2)\le D/\log 2 .
\end{equation}
This proves the theorem if $D=0$. Otherwise, divide $\Om$ by $D$ so that $D=1$.

For $s\in\Z$ and $\theta\in\Sn$ write
\[
 B_s^\theta u(x)=\int_1^2 u(x-2^s r\theta)\frac{\dd r}{r},\qquad
 B_su(x)=\int_{\Sn}B_s^\theta u(x)\dd\sigma(\theta).
\]
The kernel of $B_s$ is even, and for $v\ge0$,
\[
 B_s v(x)=\frac1{\omega}\int_{2^s\le|y|<2^{s+1}}\frac{v(x-y)}{|y|^n}\dd y
 \lesssim_n Mv(x).
\]
Thus, for $v\in A_1$ and $H\ge0$,
\begin{equation}\label{eq:dini-avg}
 \int_{\R^n}B_s H\,v\dd x
 =\int_{\R^n}H B_s v\dd x
 \lesssim_n [v]_{A_1}\int_{\R^n}H v\dd x.
\end{equation}
The variance identity and Cauchy--Schwarz give
\begin{equation}\label{eq:dini-var}
 \int_{\Sn}|(B_s^\theta-B_s)u|^2\dd\sigma(\theta)
 \le\int_{\Sn}|B_s^\theta u|^2\dd\sigma(\theta)
 \le(\log 2)B_s(|u|^2).
\end{equation}
In particular, the bound
\[
 \int_{\Sn}\|(B_s^\theta-B_s)u\|_{2,v}^2\dd\sigma(\theta)
 \lesssim_n [v]_{A_1}\|u\|_{2,v}^2
\]
is uniform in $s$. Here we average over $\theta$ before applying the $A_1$ condition.

For $v\in A_2$, the weighted version of Lemma~\ref{lem:bands} gives
\begin{equation}\label{eq:dini-lp}
 \sum_l\|\Delta_l u\|_{2,v}^2\lesssim_{n,[v]_{A_2}}\|u\|_{2,v}^2,\qquad
 \left\|\sup_{a\le b}\left|\sum_{l=a}^b u_l\right|\right\|_{2,v}^2
 \lesssim_{n,[v]_{A_2}}\sum_l\|u_l\|_{2,v}^2.
\end{equation}

\begin{lemma}\label{lem:dini-sq}
Let $w\in A_1(\R^n)$. There is a $c=c(n,[w]_{A_1})>0$ such that, for $m\in\Z$ and $u\in L^2(w)$,
\begin{equation}\label{eq:dini-band}
 \sum_s\int_{\Sn}\|(B_s^\theta-B_s)\Delta_{m-s}u\|_{2,w}^2\dd\sigma(\theta)
 \lesssim 2^{-c|m|}\|u\|_{2,w}^2 .
\end{equation}
For every finite sequence $u_j\in L^2(w)$,
\begin{equation}\label{eq:dini-shift}
 \sum_{k\in\Z}\int_{\Sn}\left\|\sum_j (B_{j+k}^\theta-B_{j+k})u_j\right\|_{2,w}^2
 \dd\sigma(\theta)\lesssim\sum_j\|u_j\|_{2,w}^2 .
\end{equation}
\end{lemma}

\begin{proof}
Subtracting the spherical average in \eqref{eq:mu} gives
\[
 (B_s^\theta-B_s)h=\mu_s^\theta*h-\int_{\Sn}\mu_s^\eta*h\dd\sigma(\eta).
\]
Subtracting the mean cannot increase the angular $L^2$ norm. By \eqref{eq:mu-decay} and Plancherel's theorem,
\[
 \sum_s\int_{\Sn}\|(B_s^\theta-B_s)\Delta_{m-s}u\|_2^2\dd\sigma(\theta)
 \lesssim_n 2^{-|m|}\sum_s\|\Delta_{m-s}u\|_2^2
 \lesssim_n 2^{-|m|}\|u\|_2^2 .
\]
Since $M(w\chi_Q)\le Mw\lesssim_n[w]_{A_1}w$, the reverse H\"older inequality \cite[Theorem~2.3]{HPR} gives $r>1$, depending only on $n$ and $[w]_{A_1}$, with
\[
 \frac1{|Q|}\int_Q w^r\dd x
 \lesssim \left(\frac1{|Q|}\int_Q w\dd x\right)^r
 \lesssim(\essinf_Q w)^r.
\]
Thus $v=w^r\in A_1\subset A_2$. By \eqref{eq:dini-avg}--\eqref{eq:dini-lp},
\[
 \sum_s\int_{\Sn}\|(B_s^\theta-B_s)\Delta_{m-s}u\|_{2,v}^2\dd\sigma(\theta)
 \lesssim\sum_s\|\Delta_{m-s}u\|_{2,v}^2\lesssim\|u\|_{2,v}^2.
\]
We now change the measure (cf.~\cite{SW}). Set $a=2^{-|m|/r}$. Split $u$ on $\{w>at\}$ and its complement for each $t>0$. On the first piece use the unweighted estimate and on the second use $1\le t^{-r}w^r$ on the output set $\{w>t\}$. This gives
\begin{align*}
 &\sum_s\int_{\Sn}\int_{\{w>t\}}
 |(B_s^\theta-B_s)\Delta_{m-s}u|^2\dd x\dd\sigma(\theta)\\
 &\qquad\lesssim 2^{-|m|}\int_{\{w>at\}}|u|^2\dd x
       +t^{-r}\int_{\{w\le at\}}|u|^2 w^r\dd x.
\end{align*}
Both integrals on the right are finite for $u\in L^2(w)$. Pointwise we have
\[
 \int_0^\infty \chi_{\{w>at\}}\dd t=\frac wa,\qquad
 w^r\int_{w/a}^{\infty} t^{-r}\dd t=\frac{a^{r-1}}{r-1}w.
\]
By Tonelli's theorem, integration in $t$ bounds the left side of \eqref{eq:dini-band} by
\[
 C\left(\frac{2^{-|m|}}a+\frac{a^{r-1}}{r-1}\right)\|u\|_{2,w}^2
 \lesssim 2^{-(1-1/r)|m|}\|u\|_{2,w}^2.
\]

To prove \eqref{eq:dini-shift}, first take Schwartz functions $u_j$. For fixed $m,k,\theta$ the frequency indices $m-j-k$ are distinct as $j$ varies. By \eqref{eq:dini-lp} and then \eqref{eq:dini-band} with $s=j+k$ for each fixed $j$,
\begin{align*}
 &\sum_k\int_{\Sn}\left\|\sum_j(B_{j+k}^\theta-B_{j+k})\Delta_{m-j-k}u_j\right\|_{2,w}^2
     \dd\sigma(\theta)\\
 &\qquad\lesssim\sum_j\sum_s\int_{\Sn}\|(B_s^\theta-B_s)\Delta_{m-s}u_j\|_{2,w}^2\dd\sigma(\theta)
 \lesssim 2^{-c|m|}\sum_j\|u_j\|_{2,w}^2 .
\end{align*}
For each fixed $j,k$,
\[
 \sum_{|m|\le N}\Delta_{m-j-k}u_j
 =(P_{N-j-k}-P_{-N-1-j-k})u_j\longrightarrow u_j
 \quad\text{in }L^2(w).
\]
Indeed the convergence is pointwise and $CMu_j$ dominates the sums. By \eqref{eq:dini-avg}--\eqref{eq:dini-var} the differences $B_{j+k}^\theta-B_{j+k}$ preserve this convergence in $L^2(w\dd x\dd\sigma)$. Take square roots in the preceding estimate and sum over $m$ in $\ell^2_k(L^2(w\dd x\dd\sigma))$. Since $\sum_m 2^{-c|m|/2}<\infty$, we obtain \eqref{eq:dini-shift} for Schwartz data. Approximation for finitely many $k$, followed by monotone convergence in the sum over $k$, proves the general case.
\end{proof}

For bounded compactly supported $u$ we first prove
\begin{equation}\label{eq:dini-good}
 \|\Ts u\|_{2,w}\lesssim\|u\|_{2,w}.
\end{equation}
For $u$ Schwartz, fix $m,\theta$ and apply the second inequality in \eqref{eq:dini-lp} to $(B_s^\theta-B_s)\Delta_{m-s}u$ with $|s|\le N$. The index $l=m-s$ reverses the order of the intervals. Integrating in $\theta$ and using \eqref{eq:dini-band}, we get
\[
 \int_{\Sn}\left\|\max_{-N\le a\le b\le N}
 \left|\sum_{s=a}^b(B_s^\theta-B_s)\Delta_{m-s}u\right|\right\|_{2,w}^2\dd\sigma(\theta)
 \lesssim 2^{-c|m|}\|u\|_{2,w}^2.
\]
As in Lemma~\ref{lem:dini-sq}, take square roots, sum in $m$ and use density for fixed $N$. The maximum has only finitely many terms, each continuous as a map into $L^2(w\dd x\dd\sigma)$ by \eqref{eq:dini-avg} and \eqref{eq:dini-var}. Letting $N\to\infty$, we obtain
\[
 \int_{\Sn}\left\|\sup_{a\le b}\left|\sum_{s=a}^b(B_s^\theta-B_s)u\right|\right\|_{2,w}^2
 \dd\sigma(\theta)\lesssim\|u\|_{2,w}^2 .
\]
For bounded compactly supported $u$, the integral over each full dyadic annulus equals
\[
 \int_{2^s\le |y|<2^{s+1}}\Om(x,y')u(x-y)\frac{\dd y}{|y|^n}
 =\omega\int_{\Sn}\Om(x,\theta)(B_s^\theta-B_s)u(x)\dd\sigma(\theta)
\]
by spherical cancellation. For fixed $x$ and $\varepsilon>0$ only finitely many full annuli contribute. By \eqref{eq:dini-bdd}, the incomplete annulus contributes at most $CMu(x)$. Hence
\[
 \Ts u(x)\lesssim Mu(x)+
 \left(\int_{\Sn}\sup_{a\le b}\left|\sum_{s=a}^b(B_s^\theta-B_s)u(x)\right|^2\dd\sigma(\theta)\right)^{1/2}.
\]
Taking $L^2(w)$ norms proves \eqref{eq:dini-good}.

Take a smooth function $0\le\psi\le1$ on $[0,\infty)$ equal to $0$ on $[0,1]$ and to $1$ on $[2,\infty)$. Put
\[
 K_\varepsilon(x,y)=\frac{\Om(x,(x-y)')}{|x-y|^n}\psi\left(\frac{|x-y|}{\varepsilon}\right),\qquad
 U^*u(x)=\sup_{\varepsilon>0}\left|\int_{\R^n}K_\varepsilon(x,y)u(y)\dd y\right|.
\]
The two cutoffs differ only on $\varepsilon\le |x-y|\le 2\varepsilon$. Thus
\begin{equation}\label{eq:dini-smooth}
 |\Ts u-U^*u|\lesssim Mu,\qquad \|U^*u\|_{2,w}\lesssim\|u\|_{2,w}.
\end{equation}

Let $f$ be bounded and compactly supported. For $\lambda>0$, take the maximal dyadic cubes $Q$ on which the Lebesgue average of $|f|$ exceeds $\lambda$. Write
\[
 f_Q=\frac1{|Q|}\int_Q f\dd x,\qquad b_Q=(f-f_Q)\chi_Q,\qquad
 g=f-\sum_Q b_Q.
\]
The cubes are disjoint, each meets the support of $f$ and $|Q|\le\|f\|_1/\lambda$. In particular $g$ has bounded support. By maximality and the $A_1$ condition,
\[
 \lambda<\frac1{|Q|}\int_Q |f|\dd x\le2^n\lambda,\qquad
 \lambda w(Q)\le[w]_{A_1}(\essinf_Q w)\int_Q|f|\dd x\le [w]_{A_1}\int_Q|f|w\dd x.
\]
Dyadic differentiation gives $|g|\le2^n\lambda$ a.e. Hence by \eqref{eq:dini-smooth},
\begin{align*}
 \|g\|_{1,w}&\le\|f\|_{1,w}+2^n\lambda\sum_Q w(Q)\lesssim\|f\|_{1,w},\\
 w\{U^*g>\lambda\}&\lesssim\lambda^{-2}\|g\|_{2,w}^2\lesssim\lambda^{-1}\|f\|_{1,w}.
\end{align*}

Choose the least nonnegative integer $k_0$ with $4\sqrt n\,2^{-k_0}\le1/2$. By the $A_1$ condition, $w(aQ)\le [w]_{A_1}a^nw(Q)$ for $a\ge1$. Thus
\[
 E=\bigcup_Q 2^{k_0+2}Q,\qquad
 w(E)\lesssim\sum_Q w(Q)\lesssim\lambda^{-1}\|f\|_{1,w}.
\]
For $k\ge k_0$ put
\[
 t_k=4\sqrt n\,2^{-k},\qquad h_k(x,\theta)=a_{t_k}(x,\theta)+2^{-k},\qquad
 \alpha_k=\widetilde\omega_1^\Om(t_k)+2^{-k}.
\]
We have $0\le h_k\lesssim_n1$ by \eqref{eq:dini-bdd}. Since the intervals $[t_k,2t_k]$ have disjoint interiors in $(0,1]$, monotonicity and $D=1$ give
\begin{equation}\label{eq:dini-osc}
 \begin{aligned}
 \int_{\Sn}h_k(x,\theta)\dd\sigma(\theta)&\le\alpha_k,\\
 \sum_{k\ge k_0}\alpha_k&\le\frac1{\log 2}\sum_{k\ge k_0}
 \int_{t_k}^{2t_k}\widetilde\omega_1^\Om(t)\frac{\dd t}{t}+\sum_{k\ge k_0}2^{-k}\lesssim1,\\
 \sum_{k\ge k_0}\int_{\Sn} h_k(x,\theta)^2\dd\sigma(\theta)&\lesssim\sum_{k\ge k_0}\alpha_k\lesssim1.
 \end{aligned}
\end{equation}

Fix $x\notin E$ satisfying \eqref{eq:dini-bdd}. Let $\ell(Q)=2^j$ and $y,z\in Q$. Choose $k$ by $2^{j+k}\le r=|x-z|<2^{j+k+1}$. Since $r\ge(2^{k_0+1}-1/2)2^j$, we have $k\ge k_0$ and
\[
 |x-y|\simeq r,\qquad |(x-y)'-(x-z)'|\le 2|y-z|/r\le2\sqrt n\,2^{-k}<t_k.
\]
Since $\psi'$ is supported on $[1,2]$,
\[
 \left|\frac{\mathrm d}{\mathrm d u}\big[u^{-n}\psi(u/\varepsilon)\big]\right|
 \le u^{-n-1}\big(n+(u/\varepsilon)|\psi'(u/\varepsilon)|\big)\lesssim u^{-n-1}.
\]
The mean value theorem for the radial factor and the definition of $a_{t_k}$ give, uniformly in $\varepsilon>0$,
\[
 |K_\varepsilon(x,y)-K_\varepsilon(x,z)|
 \lesssim r^{-n}\big(a_{t_k}(x,(x-z)')+|y-z|/r\big)
 \lesssim_n r^{-n}h_k(x,(x-z)').
\]
Using $\int b_Q=0$, subtract the average of $K_\varepsilon(x,\cdot)$ over $Q$. This yields
\begin{align*}
 U^*b_Q(x)
 &\le\sup_{\varepsilon>0}\frac1{|Q|}
 \int_Q\int_Q |b_Q(y)|\,|K_\varepsilon(x,y)-K_\varepsilon(x,z)|\dd y\dd z\\
 &\lesssim \frac{\|b_Q\|_1}{|Q|}\sum_{k\ge k_0}
 \int_{\substack{z\in Q\\ 2^{j+k}\le |x-z|<2^{j+k+1}}}
 h_k(x,(x-z)')\frac{\dd z}{|x-z|^n}.
\end{align*}

First restrict the sum to any finite collection $\mathcal F$ of bad cubes. Define
\[
 F_j=\sum_{\substack{Q\in\mathcal F\\\ell(Q)=2^j}}\frac{\|b_Q\|_1}{|Q|}\chi_Q.
\]
Since $\|b_Q\|_1\le2\int_Q |f|\dd x\le2^{n+1}\lambda|Q|$ and the cubes are disjoint,
\begin{equation}\label{eq:dini-fj}
 \begin{aligned}
 \sum_j\|F_j\|_{1,w}&=\sum_{Q\in\mathcal F}\frac{w(Q)}{|Q|}\|b_Q\|_1
 \le2[w]_{A_1}\|f\|_{1,w},\\
 \sum_j\|F_j\|_{2,w}^2&\le2^{n+1}\lambda\sum_j\|F_j\|_{1,w}
 \lesssim\lambda\|f\|_{1,w}.
 \end{aligned}
\end{equation}
Summing the estimates for $U^*b_Q$ and setting $z=x-r\theta$ gives
\begin{equation}\label{eq:dini-bad}
 U^*\left(\sum_{Q\in\mathcal F}b_Q\right)(x)
 \lesssim\sum_{k\ge k_0}\int_{\Sn} h_k(x,\theta)
 \sum_j B_{j+k}^\theta F_j(x)\dd\sigma(\theta),\qquad x\notin E.
\end{equation}
For each $k$ split the sum over $j$ into its spherical mean and its fluctuation. By Cauchy--Schwarz in $(k,\theta)$ and \eqref{eq:dini-osc}, the right side of \eqref{eq:dini-bad} is bounded by
\begin{align*}
 &\sum_{k\ge k_0}\alpha_k\sum_j B_{j+k}F_j(x)\\
 &\quad+\left(\sum_{k\ge k_0}\int_{\Sn} h_k(x,\theta)^2\dd\sigma(\theta)\right)^{1/2}
 \left(\sum_{k\ge k_0}\int_{\Sn}
 \left|\sum_j(B_{j+k}^\theta-B_{j+k})F_j(x)\right|^2\dd\sigma(\theta)\right)^{1/2}.
\end{align*}
For the first term, \eqref{eq:dini-avg}, \eqref{eq:dini-osc} and \eqref{eq:dini-fj} give
\[
 \left\|\sum_{k\ge k_0}\alpha_k\sum_j B_{j+k}F_j\right\|_{1,w}
 \lesssim \sum_{k\ge k_0}\alpha_k\sum_j\|F_j\|_{1,w}
 \lesssim\|f\|_{1,w}.
\]
In the second term the first factor is bounded by \eqref{eq:dini-osc}. For the other factor, \eqref{eq:dini-shift} and \eqref{eq:dini-fj} yield
\[
 \sum_{k\ge k_0}\int_{\Sn}
 \left\|\sum_j(B_{j+k}^\theta-B_{j+k})F_j\right\|_{2,w}^2\dd\sigma(\theta)
 \lesssim\sum_j\|F_j\|_{2,w}^2
 \lesssim\lambda\|f\|_{1,w}.
\]
All estimates hold first for finite sums in $k$ and then by monotone convergence. Chebyshev's inequality with exponents $1$ and $2$, respectively, gives
\[
 w\left\{x\notin E:U^*\left(\sum_{Q\in\mathcal F}b_Q\right)(x)>\lambda\right\}
 \lesssim\lambda^{-1}\|f\|_{1,w}.
\]
Take finite families $\mathcal F_N$ increasing to the collection of all bad cubes. Since $|K_\varepsilon(x,y)|\lesssim\varepsilon^{-n}$ and $\sum_Q\|b_Q\|_1\le2\|f\|_1$, we have
\[
 U^*(f-g)(x)
 =\sup_{\varepsilon>0}\lim_{N\to\infty}
 \left|\sum_{Q\in\mathcal F_N}\int_Q K_\varepsilon(x,y)b_Q(y)\dd y\right|
 \le\liminf_{N\to\infty}U^*\left(\sum_{Q\in\mathcal F_N}b_Q\right)(x).
\]
Apply Fatou's lemma. Combining the estimates for $E$, $U^*g$ and $U^*(f-g)$ with \eqref{eq:dini-smooth} and the weak type $(1,1)$ bound for $M$ \cite[Theorem~7.1.9(a)]{Gr} gives
\[
 w\{x:\Ts f(x)>3\lambda\}\lesssim\lambda^{-1}\|f\|_{1,w}.
\]

Let $f\in L^1(w)$. For $i=0,1,\dots$, the $A_1$ condition gives
\[
 \essinf_{B(0,2^i)}w\ge
 \frac{w(B(0,1))}{C_n[w]_{A_1}|B(0,2^i)|}.
\]
Hence $w(y)\ge c_w(1+|y|)^{-n}$ a.e., so $f\in L^1_{\rm loc}$ and
\[
 \int_{\R^n}\frac{|f(y)|}{(1+|y|)^n}\dd y<\infty .
\]
For each $x$ satisfying \eqref{eq:dini-bdd}, $|x-y|^{-n}\lesssim_n(1+|y|)^{-n}$ on $|y|>2|x|+2$. On the remaining ball, exclusion of $|x-y|\le\varepsilon$ suffices for absolute convergence. Thus all positive truncations converge absolutely on a common set of full measure and depend continuously on $\varepsilon>0$. Their supremum in modulus can be taken over positive rational radii.

Put $f_N(y)=f(y)\chi_{\{|y|\le N,\ |f(y)|\le N\}}$. By dominated convergence for each truncation, $\Ts f\le\liminf_N\Ts f_N$. Fatou's lemma and restoration of the factor $D$ give
\[
 \|\Ts f\|_{1,\infty;w}\lesssim D\|f\|_{1,w}.
\]
For $g\in C_c^\infty(\R^n)$ spherical cancellation gives convergence of $\TOm^\varepsilon g$ as in the proof of Theorem~\ref{thm:upper}. Thus
\[
 \lim_{a\downarrow0}\sup_{0<\varepsilon,\eta<a}
 |\TOm^\varepsilon f(x)-\TOm^\eta f(x)|\le 2\Ts(f-g)(x).
\]
The set where the left side exceeds $\lambda$ has weight at most $CD\|f-g\|_{1,w}/\lambda$. Density of $C_c^\infty$ in $L^1(w)$ gives a.e.\ convergence. Since $|\TOm f|\le\Ts f$, the same weak bound holds for $\TOm$. This proves Theorem~\ref{thm:dini}.

\section{Proof of Theorem~\ref{thm:rotation}}\label{sec:rotation}

We first construct a kernel on one cube for which a test function gives a large output in just one of the two orientations. Reflecting the cube and the test function in space will interchange the roles of the two coefficients in \eqref{eq:parity}.

Choose an open cap $W$ with $\overline W\subset V$ and $\overline W\cap(-\overline W)=\varnothing$. Choose nonempty open caps $W_0,W_1$ with disjoint closures contained in $W$. Fix $0\le\psi\le1$ in $C_c^\infty(W_0)$ equal to one on a neighborhood of the closure of a nonempty open cap $V_0$. Constants below may depend on $n,L$ and these fixed choices.

Put $Q=(0,1)^n$ and $Q_0=[1/4,3/4]^n$. For a sufficiently large integer $N$ take $a=\mathrm e^{-N}\le N^{-15}$. Divide $Q$ into $N^n$ congruent cubes with centers $c$. Remove from $Q_0$ the open $N^{-6}$-neighborhood of every line through two distinct centers and denote the remaining compact set by $E_N$. Each such neighborhood has volume at most $C_n N^{-6(n-1)}$ inside $Q_0$. Hence
\[
 |Q_0\setminus E_N|\le C_n N^{2n}N^{-6(n-1)}
 =C_n N^{6-4n}\longrightarrow0\qquad(n\ge2).
\]
Choose $0\le\zeta\le1$ in $C_c^\infty(Q)$ equal to one on $E_N$, with support at distance at least $N^{-6}/2$ from every such line. For $x\in\supp\zeta$ put
\[
 r_c=|x-c|,\quad v_c=(x-c)/r_c,\quad
 P_v u=u-(u\cdot v)v\quad(v\in\Sn).
\]
Since $N^{-6}/2\le r_c\le\sqrt n$ and $|c-d|\ge N^{-1}$ for $c\ne d$, the area of the triangle with vertices $x,c,d$ gives
\[
 |P_{v_c}v_d|
 =\frac{|c-d|\dist(x,\operatorname{line}(c,d))}{r_c r_d}
 \ge\frac{N^{-7}}{2n}.
\]
It follows that for each $x\in\supp\zeta$ all the caps of chordal radii $2a/r_c$ centered at $\pm v_c$ are pairwise disjoint. Indeed, for $c\ne d$,
\[
 \min_{\pm}|v_c\pm v_d|\ge |P_{v_c}v_d|
 \ge\frac{N^{-7}}{2n}>8N^{-9}\ge\frac{2a}{r_c}+\frac{2a}{r_d}.
\]
The two antipodal points for the same center are distance $2$ apart. Take a smooth function $0\le\chi\le1$ equal to one on $[0,1]$ and zero on $[2,\infty)$. For $0<\tau<1/10$ to be fixed below put
\begin{equation}\label{eq:oriented}
 U(x,\theta)=\zeta(x)\sum_c\psi(v_c)
 \chi\left(\frac{r_c|\theta-v_c|}{2\tau a}\right).
\end{equation}
Set $U=0$ off $\supp\zeta$. This is smooth since $\zeta$ vanishes near the centers and $\chi$ is constant near zero. A nonzero summand requires $v_c\in\supp\psi$ and $|\theta-v_c|<4\tau a/r_c$. For large $N$ the angular support lies in $W_0$ and at most one summand is nonzero at any point. Thus $0\le U\le1$ and
\begin{equation}\label{eq:rot-caps}
 \sigma\{\theta: U(x,\theta)\ne0\}
 \lesssim\sum_c (a/r_c)^{n-1}\lesssim N^{7n-6}a^{n-1}.
\end{equation}

To cancel the spherical moments of $U$, choose $0\le\rho\in C_c^\infty(W_1)$ with $\int_{\Sn}\rho\dd\sigma=1$. The restrictions to $\Sn$ of real polynomials of degree at most $L$ form a finite-dimensional space. A nonzero restriction is real analytic and cannot vanish on the open set $\{\rho>0\}$. Thus this space has an orthonormal basis $P_1,\ldots,P_m$ with respect to $\rho\dd\sigma$. Set
\[
 H(x,\theta)=\rho(\theta)\sum_{\ell=1}^m P_\ell(\theta)
 \int_{\Sn}U(x,\eta)P_\ell(\eta)\dd\sigma(\eta),\qquad
 K_N=U-H .
\]
By orthonormality and \eqref{eq:rot-caps}, for $1\le k\le m$ we have
\begin{align*}
 \int_{\Sn} H(x,\theta)P_k(\theta)\dd\sigma(\theta)
 &=\int_{\Sn} U(x,\theta)P_k(\theta)\dd\sigma(\theta),\\
 \sup_x\|H(x,\cdot)\|_{C^1(\Sn)}
 &\lesssim\sup_x\|U(x,\cdot)\|_1\lesssim N^{7n-6}a^{n-1}.
\end{align*}
Thus $K_N$ has vanishing spherical moments through degree $L$. The angular supports of $U,H$ are disjoint, so for large $N$ we have $K_N\in C_c^\infty(Q\times W)$ and $|K_N|\le1$. For $L=0$ the correction is simply $\rho(\theta)\int_{\Sn}U(x,\eta)\dd\sigma(\eta)$.

Disjointness of the caps in \eqref{eq:oriented} gives $\|\nabla_{\Sn}U(x,\cdot)\|_\infty\lesssim_\tau a^{-1}$. Let $\|R-I\|\le t\le1$. The shorter arc joining $\theta$ to $R\theta$ has length at most $\pi t/2$, so
\begin{align*}
 |U(x,R\theta)-U(x,\theta)|&\lesssim_\tau \min\{1,t/a\},\\
 |H(x,R\theta)-H(x,\theta)|&\lesssim N^{7n-6}a^{n-1}t .
\end{align*}
The first difference is nonzero on a set of measure at most twice the left side of \eqref{eq:rot-caps}. For $1\le r<\infty$, $0<\delta\le1$ and $\delta r<n-1$, the inequality $\min\{1,t/a\}\le(t/a)^\delta$ gives
\begin{equation}\label{eq:grid-rotation}
\begin{aligned}
 \omega_r^{K_N}(t)
 &\lesssim_{\tau,r} N^{(7n-6)/r}a^{(n-1)/r}\min\{1,t/a\}
       +N^{7n-6}a^{n-1}t\\
 &\le\left(N^{(7n-6)/r}\mathrm e^{-N((n-1)/r-\delta)}
       +N^{7n-6}\mathrm e^{-N(n-1)}\right)t^\delta
 \lesssim_{r,\delta} t^\delta .
\end{aligned}
\end{equation}
Once $\tau$ is fixed, the constants are independent of $N$.

We now test the two orientations on the same function. Fix a nonnegative $\varphi\in C_c^\infty(B(0,1))$ of integral one and set
\[
 \varphi_t(z)=t^{-n}\varphi(z/t),\qquad
 f_N(z)=N^{-n}\sum_c[\varphi_{\tau a}(z-c)-\varphi_a(z-c)].
\]
Each difference has integral zero, is supported in $B(c,a)\subset Q$ and has absolute value at most $C_\tau |B(c,a)|^{-1}$. The atomic definition gives
\[
 \|f_N\|_1\le2,\qquad
 \|f_N\|_{\HH(\R^n)}\le N^{-n}\sum_c C_\tau=C_\tau.
\]

Fix $x\in E_N$. Since $r_c\ge N^{-6}>a$, all principal values below are ordinary integrals. For $z=c+au$, $|u|\le1$, put $\theta=(x-z)^{\prime}$. The inequality $|v^{\prime}-w^{\prime}|\le2|v-w|/|w|$ gives
\[
 \tfrac12 r_c\le|x-z|\le2r_c,\qquad
 |\theta-v_c|\le 2a|u|/r_c .
\]
By disjointness of the caps and their antipodes, only the term at $c$ can contribute to $U(x,\theta)$, and $U(x,-\theta)=0$. For $|u|\le\tau$ we have $U(x,\theta)=\psi(v_c)$. If $U(x,\theta)\ne0$, then
\[
 |P_{v_c}u|=\frac{|x-z|}{a}|P_{v_c}\theta|
 \le\frac{2r_c}{a}|\theta-v_c|\le8\tau .
\]
Integrating in the $n-1$ directions perpendicular to $v_c$, we obtain
\begin{align*}
 \int_{\R^n}\frac{U(x,(x-z)^{\prime})}{|x-z|^n}\varphi_{\tau a}(z-c)\dd z
 &\ge 2^{-n}\psi(v_c)r_c^{-n},\\
 \int_{\R^n}\frac{U(x,(x-z)^{\prime})}{|x-z|^n}\varphi_a(z-c)\dd z
 &\le 2^n\psi(v_c)r_c^{-n}
 \int_{|P_{v_c}u|\le8\tau}\varphi(u)\dd u\\
 &\le C_n\tau^{n-1}\psi(v_c)r_c^{-n}.
\end{align*}
Fix $\tau$ so that $C_n\tau^{n-1}\le2^{-n-1}$. It follows that
\[
 \int_{\R^n}\frac{U(x,(x-z)^{\prime})}{|x-z|^n}f_N(z)\dd z
 \ge 2^{-n-1}N^{-n}\sum_c\frac{\psi(v_c)}{r_c^n}.
\]
Choose $A>\sqrt n$ sufficiently large that $\psi=1$ at every point within distance $\sqrt n/A$ of $V_0$. If $y$ lies in the cell centered at $c$, $(x-y)^{\prime}\in V_0$ and $A/N<|x-y|<1/4$, then
\[
 |v_c-(x-y)^{\prime}|\le\frac{2|y-c|}{|x-y|}\le\frac{\sqrt n}{A},
 \qquad r_c\le2|x-y|.
\]
Since $B(x,1/4)\subset Q$, integration cell by cell over this sector gives
\[
 N^{-n}\sum_c\frac{\psi(v_c)}{r_c^n}
 \ge 2^{-n}\int_{\substack{(x-y)^{\prime}\in V_0\\A/N<|x-y|<1/4}}
 \frac{\dd y}{|x-y|^n}
 =2^{-n}\omega\sigma(V_0)\log\frac N{4A}\gtrsim\log N .
\]
Since $\dist(x,\supp f_N)\ge N^{-6}/2$, the correction satisfies
\[
 \left|\int_{\R^n}\frac{H(x,\pm(x-z)^{\prime})}{|x-z|^n}f_N(z)\dd z\right|
 \le (2N^6)^n\|H(x,\cdot)\|_\infty\|f_N\|_1
 \lesssim N^{13n-6}\mathrm e^{-N(n-1)}\longrightarrow0 .
\]
Write $K_N^\vee(x,\theta)=K_N(x,-\theta)$. Since $U(x,-(x-z)^{\prime})=0$ for every $z\in\supp f_N$, there is a constant $c_0>0$ such that for all sufficiently large $N$,
\begin{equation}\label{eq:grid-output}
 T_{K_N}f_N(x)\ge c_0\log N,\qquad
 |T_{K_N^\vee}f_N(x)|\le1\qquad(x\in E_N).
\end{equation}

To handle all coefficient pairs at once, we alternate the construction and its spatial reflection on disjoint cubes. Choose increasing integers $N_j$ with $\log N_j\ge j^3$ so that all preceding estimates hold. Put $u_j=3je_1$, $s_j=(-1)^j$ and define
\begin{equation}\label{eq:grid-series}
 \Phi(x,\theta)=\sum_{j\ge1}\frac1j K_{N_j}\big(s_j(x-u_j),\theta\big),
 \qquad g_j(z)=f_{N_j}\big(s_j(z-u_j)\big).
\end{equation}
The cubes $u_j+s_j Q$ are pairwise disjoint and locally finite. Hence $\Phi$ is jointly smooth, has the required support and vanishing moments, is bounded by $1/j$ on the $j$th cube and vanishes elsewhere. Translation and reflection preserve the atomic norm, so
\[
 \int_{\R^n}g_j\dd x=0,\qquad
 \sup_j\|g_j\|_{\HH(\R^n)}\le C_\tau.
\]
Now fix $(\alpha,\beta)\ne(0,0)$ and take $\Om$ as in \eqref{eq:parity}. For $x\in E_{N_j}$ write $N=N_j$. Substituting $z=u_j+s_j y$ gives
\[
 j\,\TOm g_j(u_j+s_j x)=
 \begin{cases}
  \alpha T_{K_N}f_N(x)+\beta T_{K_N^\vee}f_N(x),&s_j=1,\\
  \beta T_{K_N}f_N(x)+\alpha T_{K_N^\vee}f_N(x),&s_j=-1 .
 \end{cases}
\]
Take even $j$ if $|\alpha|\ge|\beta|$ and odd $j$ otherwise. Along this subsequence, \eqref{eq:grid-output} gives
\[
 |\TOm g_j(u_j+s_j x)|
 \ge\frac{\max\{|\alpha|,|\beta|\}}{j}(c_0\log N_j-1)
 \longrightarrow\infty\qquad(x\in E_{N_j}).
\]
Since $|u_j+s_j E_{N_j}|=|E_{N_j}|\ge |Q_0|/2$, taking half the lower bound as the level gives $\|\TOm g_j\|_{1,\infty}\to\infty$. Dividing $g_j$ by $C_\tau$ proves \eqref{eq:parity-weak}. Only the choice of testing subsequence depends on the coefficients.

It remains to estimate the size and angular moduli of the kernel. By \eqref{eq:grid-series} and $W\cap(-W)=\varnothing$,
\[
 \sup_{\theta\in\Sn}|\Om(x,\theta)|
 \le\frac{\max\{|\alpha|,|\beta|\}}{j}
 \qquad(x\in u_j+s_j Q).
\]
Off these cubes $\Om=0$, so $\|\Om\|_\infty\le\max\{|\alpha|,|\beta|\}$. Since $R(-\theta)=-R\theta$, \eqref{eq:grid-rotation} gives, for $1\le r<\infty$, $0<\delta\le1$ and $\delta r<n-1$,
\begin{equation}\label{eq:rot-power}
 \omega_r^\Om(t)
 \le (|\alpha|+|\beta|)\sup_{j\ge1}\frac{\omega_r^{K_{N_j}}(t)}j
 \lesssim_{r,\delta} (|\alpha|+|\beta|)t^\delta,\qquad 0<t\le1.
\end{equation}
For each finite $r\ge1$ choose $\delta=\min\{1,(n-1)/(2r)\}$. Then
\[
 \int_0^1\omega_r^\Om(t)\frac{\dd t}{t}
 \lesssim_{r,\delta} (|\alpha|+|\beta|)\int_0^1t^{\delta-1}\dd t
 =\frac{|\alpha|+|\beta|}{\delta}<\infty .
\]

We finish with a direct lower bound for the local modulus. Fix $N=N_j$ and $x\in E_N$. For $\theta\in V_0$ take the center $c$ of a grid cell containing $x-\theta/8$. Then
\[
 |v_c-\theta|\le16|x-c-\theta/8|\le 8\sqrt n/N .
\]
For large $N$ we have $\psi(v_c)=1$, whence $K_N(x,v_c)=1$. By \eqref{eq:rot-caps} and the support of $H$, we have $K_N(x,\theta)=0$ on a subset of $V_0$ of measure at least $\sigma(V_0)/2$. Also $K_N(x,-v_c)=K_N(x,-\theta)=0$ since $W\cap(-W)=\varnothing$. For these directions and $X=u_j+s_j x$,
\[
 |\Om(X,v_c)-\Om(X,\theta)|=\frac{|\alpha|}j,\qquad
 |\Om(X,-v_c)-\Om(X,-\theta)|=\frac{|\beta|}j .
\]
Integrating over this set and its antipodal image in \eqref{eq:localdini} and applying \eqref{eq:rot-compare}, we get
\[
 \omega_\infty^\Om(t)\ge\widetilde\omega_1^\Om(t)
 \ge\frac{\sigma(V_0)}{2j}(|\alpha|+|\beta|)
 \qquad(8\sqrt n/N_j\le t\le1).
\]
Consequently,
\[
 \int_0^1\omega_\infty^\Om(t)\frac{\dd t}{t}
 \ge D
 \ge\frac{\sigma(V_0)(|\alpha|+|\beta|)}{2j}
 \log\frac{N_j}{8\sqrt n}\longrightarrow\infty .
\]
This proves Theorem~\ref{thm:rotation}.

\Needspace{12\baselineskip}
\section{Some remarks}\label{sec:notes}

\subsection{Sharpness of the weight class}

For $q'\le p<\infty$, the inclusion $A_s\subseteq A_{p/q'}$ gives \eqref{eq:wq} for every $w\in A_s$ with $1\le s\le p/q'$. The next example shows that the index $p/q'$ cannot be increased even for convolution kernels in the smaller class $L^q(\Sn)\subset L^{q,\infty}(\Sn)$.

\begin{proposition}\label{prop:weight-sharp}
Let $n\ge2$, $1<q<\infty$ and $q'=q/(q-1)$. For either prescribed parity there exists a real mean-zero convolution kernel $\Om\in L^q(\Sn)$ such that for every pair $p,s$ satisfying
\[
 1<p<\infty,\qquad 1\le s<\infty,\qquad s>p/q',
\]
there is a weight $w\in A_s(\R^n)$ for which
\[
 \sup_{0\ne f\in C_c^\infty(\R^n)}
 \frac{\|\TOm f\|_{p,\infty;w}}{\|f\|_{p,w}}=\infty .
\]
In particular, one may take $s=1$ when $1<p<q'$.
\end{proposition}

\begin{proof}
Write $d=n-1$, $x=(x_1,x_\perp)\in\R\times\R^d$ and $t=|\theta_\perp|$. Put
\[
 K(\theta)=\frac{t^{-d/q}}{\log(\mathrm e/t)}\quad(t>0),\qquad K(\pm e_1)=0.
\]
Near the poles write $\theta=(\pm\sqrt{1-|u|^2},u)$. Since $\dd\sigma\asymp\dd u$ and $t=|u|$ there,
\[
 \int_{\Sn}K^q\dd\sigma
 \lesssim 1+\int_0^{1/2}\frac{\dd t}{t\log^q(\mathrm e/t)}<\infty .
\]
Define the odd and even kernels by
\[
 \Om_{\mathrm o}(\theta)=\sgn(\theta_1)K(\theta),\qquad
 \Om_{\mathrm e}(\theta)=K(\theta)-\int_{\Sn}K\,\dd\sigma .
\]
Both have mean zero by symmetry and the normalization $\sigma(\Sn)=1$. Fix either kernel $\Om$. Given $p,s$ as in the proposition, choose
\[
 \frac{p}{s q'}<\tau<1,\qquad
 \alpha=d(s-1)\tau,\qquad \beta=d\tau .
\]
Then $0<\beta<d$ and $\alpha+\beta=ds\tau>pd/q'$. We have $0<\alpha<d(s-1)$ if $s>1$ and $\alpha=0$ if $s=1$. Let
\[
 \begin{gathered}
 I_-=[-3,-2],\qquad I_+=[2,3],\qquad E_\pm=I_\pm\times\{0\},\\
 D_\pm(x)=\min\{1,\dist(x,E_\pm)\},\qquad
 w(x)=D_-(x)^\alpha D_+(x)^{-\beta}\quad(x\notin E_-\cup E_+).
 \end{gathered}
\]
Set $w=1$ on both segments.

To verify $w\in A_s$, first take an axis-parallel cube $Q$ of side length $\ell<1/2$. If $\dist(Q,E_\pm)\ge\ell$, the ratio of the supremum of $D_\pm$ on $Q$ to its infimum is at most $1+\sqrt n$. Thus $\sup_Q w\lesssim\inf_Q w$ if both distances are at least $\ell$.

If $\dist(Q,E_\pm)<\ell$, the truncated distance to the other segment is identically one on $Q$, and $|x_\perp|\le C_n\ell$ there. For $\gamma\ge0$ we have $D_\pm^\gamma\lesssim\ell^\gamma$. For $-d<\gamma<0$, the bound $D_\pm^\gamma\le1+|x_\perp|^\gamma$ gives
\[
 \langle D_\pm^\gamma\rangle_Q
 \le 1+\frac{\ell}{\ell^n}\int_{|z|\le C_n\ell}|z|^\gamma\dd z
 \lesssim 1+\ell^{-d}\int_0^{C_n\ell}r^{d-1+\gamma}\dd r
 \lesssim\ell^\gamma .
\]
For $s>1$, both $\gamma=\alpha$ and $\gamma=-\beta$ satisfy $-d<\gamma<d(s-1)$. Hence
\[
 \langle w\rangle_Q\langle w^{-1/(s-1)}\rangle_Q^{s-1}
 \lesssim\ell^\gamma\big(\ell^{-\gamma/(s-1)}\big)^{s-1}=1.
\]
For $s=1$ we have $w=D_+^{-\beta}$ almost everywhere. Near $E_-$ the weight is one, and if $\dist(Q,E_+)<\ell$, then
\[
 \langle w\rangle_Q\lesssim\ell^{-\beta}\lesssim\essinf_Q w .
\]
By local integrability and the compact support of $w-1$, for $\ell\ge1/2$ we have
\[
 \langle w\rangle_Q\le1+2^n\|w-1\|_1 .
\]
The same bound with $w$ replaced by $w^{-1/(s-1)}$ holds for $s>1$. For $s=1$ we have $w\ge1$. This proves $w\in A_s$.

Let $0<\delta<1/4$ and $U_\pm=I_\pm\times B_d(0,\delta)$. Since $D_\pm(x)=|x_\perp|$ on $U_\pm$,
\[
 w(U_-)\asymp\int_0^\delta r^{d-1+\alpha}\dd r\asymp\delta^{d+\alpha},
 \qquad
 w(U_+)\asymp\int_0^\delta r^{d-1-\beta}\dd r\asymp\delta^{d-\beta}.
\]
Choose $0\le f_\delta\le1$ smooth, supported in the interior of $U_-$ and equal to one on its concentric half-dilate. Then
\[
 \int_{\R^n}f_\delta\dd x\asymp\delta^d,\qquad
 \|f_\delta\|_{p,w}\le w(U_-)^{1/p}\lesssim\delta^{(d+\alpha)/p}.
\]
For $x\in U_+$ and almost every $z\in U_-$,
\[
 4\le|x-z|\le7,\qquad x_1>z_1,\qquad
 0<\frac{|x_\perp-z_\perp|}{|x-z|}\le\frac\delta2.
\]
The function $t^{-d/q}/\log(\mathrm e/t)$ is decreasing near zero and tends to infinity as $t\downarrow0$. For sufficiently small $\delta$, $K((x-z)')$ is at least twice the spherical mean of $K$. Thus for either kernel,
\[
 \Om((x-z)')\ge\tfrac12 K((x-z)')\gtrsim
 \frac{\delta^{-d/q}}{\log(\mathrm e/\delta)} .
\]
The two cylinders are at least four units apart. For $x\in U_+$ we obtain
\[
 \TOm f_\delta(x)
 =\int_{U_-}\frac{\Om((x-z)')}{|x-z|^n}f_\delta(z)\dd z
 \ge c\,\frac{\delta^{d/q'}}{\log(\mathrm e/\delta)} .
\]
Let $\lambda_\delta$ be half the lower bound on the right. By the definition of the weak quasi-norm,
\[
 \frac{\|\TOm f_\delta\|_{p,\infty;w}}{\|f_\delta\|_{p,w}}
 \ge \lambda_\delta\left(\frac{w(U_+)}{w(U_-)}\right)^{1/p}
 \gtrsim\frac{\delta^{d/q'-(\alpha+\beta)/p}}{\log(\mathrm e/\delta)}
 \longrightarrow\infty\qquad(\delta\downarrow0),
\]
since $d/q'-(\alpha+\beta)/p=d(1/q'-s\tau/p)<0$. The inequality $|\TOm f_\delta|\le\Ts f_\delta$ gives the same failure for the maximal truncation. When $1<p<q'$ we have $1>p/q'$, so we may take $s=1$.
\end{proof}

\Needspace{10\baselineskip}
\subsection{Rotational and local Dini conditions}\label{sec:dini-classes}

Since $\sigma(\Sn)=1$ and $|R\theta-\theta|\le\|R-I\|$, for $1\le p\le q\le\infty$ we have
\[
 \omega_p^\Om(t)\le\omega_q^\Om(t),\qquad
 \widetilde\omega_p^\Om(t)\le\widetilde\omega_q^\Om(t),\qquad
 \omega_p^\Om(t)\le\widetilde\omega_p^\Om(t).
\]
Integration gives the rightward and upward inclusions in the diagram.

For $\Om\in D_\infty$, choose a Borel representative satisfying the rotational $L^\infty$-Dini condition and set the exceptional sections that are not integrable or have nonzero mean equal to zero. By monotonicity, $\omega_\infty^\Om(t)\to0$ as $t\downarrow0$. Put
\[
 B_m(\theta)=\{\xi\in\Sn:|\xi-\theta|<1/m\},\qquad
 F_m(x,\theta)=\frac1{\sigma(B_m(\theta))}
 \int_{B_m(\theta)}\Om(x,\xi)\dd\sigma(\xi).
\]
For $|\theta-\eta|\le t\le1$, take $R\in SO(n)$ with $R\theta=\eta$ and $\|R-I\|=|\theta-\eta|$. Since $RB_m(\theta)=B_m(\eta)$,
\[
 |F_m(x,\eta)-F_m(x,\theta)|
 \le\frac1{\sigma(B_m(\theta))}
 \int_{B_m(\theta)}|\Om(x,R\xi)-\Om(x,\xi)|\dd\sigma(\xi)
 \le\omega_\infty^\Om(t).
\]
For each fixed $x$, spherical differentiation gives convergence to $\Om(x,\cdot)$ on a dense set of full measure. Choosing a finite $t$-net $E$ of the sphere in this set gives
\[
 \sup_{\theta\in\Sn}|F_m(x,\theta)-F_k(x,\theta)|
 \le 2\omega_\infty^\Om(t)+\max_{\xi\in E}|F_m(x,\xi)-F_k(x,\xi)|.
\]
Letting $m,k\to\infty$ and then $t\downarrow0$ gives uniform convergence. The limit is a Borel representative with continuous angular sections. By \eqref{eq:rot-compare}, its local $L^\infty$-Dini integral is at most $\int_0^1\omega_\infty^\Om(t)\dd t/t$. This proves $D_\infty=\widetilde D_\infty$. Polar coordinates show that this change of representative preserves the truncations almost everywhere.

Theorem~\ref{thm:rotation} supplies a single kernel satisfying
\[
 \Om\in L^\infty(\R^n\times\Sn)\cap\bigcap_{1\le r<\infty}D_r,
 \qquad \Om\notin\widetilde D_1 .
\]
Indeed, if some representative satisfied the local $L^1$-Dini condition, Theorem~\ref{thm:dini} with $w=1$ would contradict \eqref{eq:parity-weak}. Thus each upward inclusion is strict. For this kernel the finite-exponent Dini integrals have no common bound. Indeed, since $\sigma(\Sn)=1$, taking the suprema over $x,R$ and $r$ in either order gives $\omega_r^\Om(t)\uparrow\omega_\infty^\Om(t)$. Monotone convergence yields
\[
 \lim_{r\to\infty}\int_0^1\omega_r^\Om(t)\frac{\dd t}{t}
 =\int_0^1\omega_\infty^\Om(t)\frac{\dd t}{t}=\infty.
\]

To prove strictness along both rows, fix $1\le a<\infty$ and put
\[
 \ell_k=(k\log^2 k)^{-a}\quad(k\ge3),\qquad
 \theta_1+i\theta_2=s\,\mathrm e^{iu},\quad s\ge0,\quad -\pi<u\le\pi .
\]
Choose smooth cutoffs $\zeta,\lambda,\chi$ with values in $[0,1]$. Take $\zeta\in C_c^\infty(B(0,1))$ equal to $1$ on $B(0,1/2)$ and $\lambda$ equal to $0$ on $[0,1/2]$ and to $1$ on $[3/4,1]$. Take $\chi\in C_c^\infty((-1,1))$ even and equal to $1$ on $[-1/2,1/2]$. Define
\[
 \Om(x,\theta)=\sum_{k\ge3}\zeta(x-3ke_1)\lambda(s)
       \chi(u/\ell_k)\sin(2^k u).
\]
Set $\Om=0$ when $s=0$. The spatial supports are disjoint and locally finite. The angular factors vanish near $s=0$ and the branch cut of the argument. Thus $\Om$ is bounded and jointly smooth. Reflection in $u=0$ gives spherical mean zero. By rotation invariance, for $0<c<1$ the distribution of $u$ on $s\ge c$ is a positive constant multiple of Lebesgue measure. This includes $n=2$, when $s=1$.

For $1\le r\le\infty$, with $1/\infty=0$, we claim that for all sufficiently large $m$,
\[
 \omega_r^\Om(2^{-m})\asymp\widetilde\omega_r^\Om(2^{-m})
 \asymp\ell_m^{1/r}.
\]
If $k<m/2$, the angular gradient is bounded by $C(1+\ell_k^{-1}+2^k)\lesssim_a 2^k$, since the argument has bounded derivative on the support. The oscillation at distance $2^{-m}$ is therefore at most $C_a2^{-m/2}$. If $k\ge m/2$, the local oscillation is at most $2$ and vanishes outside the $2^{-m}$-neighborhood of the angular support. This neighborhood lies in $s\ge1/3$, $|u|\le\ell_k+C2^{-m}$, and hence has measure at most $C_a(\ell_m+2^{-m})$. It follows that
\[
 \widetilde\omega_r^\Om(2^{-m})
 \lesssim_a 2^{-m/2}+(\ell_m+2^{-m})^{1/r}
 \lesssim_a \ell_m^{1/r}.
\]

For the lower bound take $k=m+2$, $|x-3ke_1|<1/2$, and let $R$ rotate the first coordinate plane through $\pi 2^{-k}$. Then $\|R-I\|\le\pi 2^{-k}<2^{-m}$. Since $2^k\ell_k\to\infty$, both angular cutoffs equal $1$ before and after rotation on $s\ge3/4$, $|u|\le\ell_k/4$. Thus
\[
 \big|\Om(x,R\theta)-\Om(x,\theta)\big|=2|\sin(2^k u)|.
\]
On each full period, $|\sin(2^ku)|\ge1/2$ on a fraction $2/3$ of the period. The number of full periods in the interval tends to infinity. Hence the difference is at least $1$ on a set of directions of measure $\gtrsim\ell_k$. This gives $\omega_r^\Om(2^{-m})\gtrsim\ell_k^{1/r}\asymp\ell_m^{1/r}$. The lower bound holds for every representative since $x$ ranges over a set of positive measure and rotations preserve spherical null sets.

By monotonicity and $\ell_{m+1}\asymp\ell_m$,
\[
 \int_{2^{-m-1}}^{2^{-m}}\omega_r^\Om(t)\frac{\dd t}{t}
 \asymp\int_{2^{-m-1}}^{2^{-m}}\widetilde\omega_r^\Om(t)\frac{\dd t}{t}
 \asymp\ell_m^{1/r}.
\]
At $r=a$ the series $\sum_{m\ge3}(m\log^2m)^{-1}$ converges. For $r>a$, choose $a/r<b<1$. Then $\ell_m^{1/r}\ge m^{-b}$ for all large $m$. Consequently,
\[
 \Om\in\widetilde D_r\quad\Longleftrightarrow\quad
 \Om\in D_r\quad\Longleftrightarrow\quad
 \sum_{m\ge3}(m\log^2m)^{-a/r}<\infty
 \quad\Longleftrightarrow\quad r\le a .
\]
For $1\le p<q\le\infty$, taking $a=p$ gives a kernel in $\widetilde D_p$ outside $D_q$. This proves strictness along both rows. Together with Theorem~\ref{thm:rotation}, it also gives incomparability of $\widetilde D_p$ and $D_q$ when $q<\infty$. In particular, $a=1$ gives a kernel satisfying the local $L^1$-Dini condition and failing the rotational $L^r$-Dini condition for every $r>1$.

\Needspace{5\baselineskip}
\section*{Declaration of AI use}
OpenAI Codex (GPT-6) assisted in developing and checking the proofs and in preparing the manuscript.

\section*{Acknowledgments}
D.~Fan was partially supported by the National Key R\&D Program of China (Grant No.~2022YFA1005703) and the National Natural Science Foundation of China (Grant Nos.~12571109 and~12371105).

\end{document}